\documentclass[11pt,a4paper,reqno]{amsart}
\usepackage[T1]{fontenc}
\usepackage{lmodern,microtype,mathtools,amssymb,amsthm,mathrsfs,booktabs,longtable,array}
\usepackage[margin=25mm]{geometry}
\usepackage{needspace}
\usepackage{xcolor}
\usepackage[colorlinks=true,linkcolor=black,citecolor=black,urlcolor=black]{hyperref}
\newcommand{\revision}[1]{#1} 
\newif\ifshowrevisions
\showrevisionstrue 

\newcommand{\g}{\mathfrak g}\newcommand{\h}{\mathfrak h}
\newcommand{\C}{\mathbb C}
\newcommand{\A}{\mathcal A}\newcommand{\Om}{\mathcal O_{\min}}
\newcommand{\Sym}{\operatorname{Sym}}\newcommand{\gr}{\operatorname{gr}}
\newcommand{\ad}{\operatorname{ad}}\newcommand{\tr}{\operatorname{tr}}
\newcommand{\Span}{\operatorname{span}}
\newtheorem*{ack}{Acknowledgements}

\newtheorem{theorem}{Theorem}[section]
\newtheorem{proposition}[theorem]{Proposition}
\newtheorem{lemma}[theorem]{Lemma}
\newtheorem{corollary}[theorem]{Corollary}
\theoremstyle{definition}\newtheorem{definition}[theorem]{Definition}
\theoremstyle{remark}\newtheorem{remark}[theorem]{Remark}
\numberwithin{equation}{section}

\title[Quantum integrable systems on minimal nilpotent orbits]{Quantum integrable systems on minimal nilpotent orbits}
\author{Sirui Yu}
\address{School of Science, Southwest Petroleum University, Chengdu 610500, P.R. China}
\email{banaenoptera@163.com}
\date{}


\begin{document}

\begin{abstract}
Let $\g$ be a complex simple Lie algebra and $J$ a Joseph ideal
in $U=U(\g)$. We describe a quantization of Tu's integrable system~\cite{tu} on the
minimal nilpotent orbit by constructing pairwise commuting lifts
of its Hamiltonians in $U/J$.
We show that PBW symmetrization gives commuting lifts of the
Hamiltonians of degree at most three in every type, yielding
complete quantum integrable systems in all types except $E_7$ and $E_8$.
In these two exceptional types, we derive a Lie-theoretic formula reconstructing the classical Hamiltonians from iterated Poisson brackets with quadratic functions. We then establish the commutativity of the quantum lifts by constructing a surjective homomorphism
from the Yangian $Y(\g)$ at $\hbar=1$ to $U/J$.
\end{abstract}
\maketitle

\setcounter{tocdepth}{1}
{\small\tableofcontents}

\section{Introduction}\label{sec:intro}
Let $\g$ be a complex simple Lie algebra and let $\Om$ be its minimal
nonzero nilpotent orbit, equipped with the Kirillov--Kostant--Souriau
symplectic form. Tu~\cite{tu} constructed a completely
integrable system on $\Om$ for every such $\g$. Using the exponential
map into the affine Grassmannian and the equations of Schubert divisors
on the flag variety, he expressed the Hamiltonians in terms of matrix
coefficients of the fundamental representations of $\g$
(see \cite[Lemma~2.10, Proposition~2.11 and Section~3.1]{tu}).

In \cite[Section~4.2]{tu}, Tu also discusses Travkin's proposal to quantize
these Hamiltonians using powers of the Casimir tensor.
Let $U=U(\g)$ be the universal enveloping algebra of $\g$ and let
$J$ be a Joseph ideal in $U$. Then $U/J$ is a filtered quantization
of the coordinate ring of $\overline\Om$.
Motivated by this proposal, we construct pairwise commuting lifts
of these Hamiltonians to $U/J$ in every Lie type.

\subsection{Classical Hamiltonians and main result}
Fix a Cartan subalgebra $\h\subseteq\g$ and a system of positive roots.
Let $\alpha_i$ and $\omega_i$, $1\le i\le\ell$, be the simple roots
and fundamental weights, where $\ell=\dim\h$. We normalize the invariant
form $\kappa$ on $\g$ so that all long roots have squared length $2$
for the induced form $(\, ,\,)$ on $\h^*$.

In each fundamental representation $\pi_i:\g\to\operatorname{End}V(\omega_i)$,
choose a highest-weight vector $v_i$. Let $v^i\in V(\omega_i)^*$ take
the value $1$ on $v_i$ and vanish on the other weight spaces.
Following Tu~\cite[Propositions~3.1--3.2]{tu}, set
\[
 f_{d,i}(x)=\langle v^i,\pi_i(x)^dv_i\rangle
 \qquad(x\in\g,\ d\ge1).
\]
We denote the restrictions to $\overline\Om$ and $\Om$ by the same symbols.
Let $\theta$ be the highest root and $a_i=\omega_i(\theta^\vee)$ the
coefficient of $\alpha_i^\vee$ in $\theta^\vee$. Tu's complete integrable
system on $\Om$ consists of the functions
\[
 \{f_{d,i}\mid 1\le i\le\ell,\ 1\le d\le a_i\},\qquad
 \sum_i a_i=h^\vee-1=\tfrac12\dim\Om,
\]
where $h^\vee$ is the dual Coxeter number. These functions are
algebraically independent and pairwise Poisson commute by
\cite[Theorem~1.1(2)]{tu}.
To identify the degree bounds in that theorem,
we use the highest-root $\mathfrak{sl}_2$ argument of
Section~\ref{subsec:classical-generating-series}. It gives
$\pi_i(x)^{a_i+1}=0$ on $\overline\Om$ in every type, so Tu's degree
bound at node $i$ is at most $a_i$. Since Tu's system has
$\tfrac12\dim\Om$ members, equality holds at every node.

Let $q:U\to\A=U/J$ be the quotient map.
Outside type~$A$, $J$ is the unique completely prime primitive ideal
with associated variety $\overline\Om$ \cite[Theorem~3.1]{gs}.
In type~$A$, we take $J=J_\zeta$ for any $\zeta\in\C$ and write
$q_\zeta$ for $q$ \cite[Theorem~3.6(1)]{chy}. The induced Poincar\'e--Birkhoff--Witt
(PBW) filtration gives an isomorphism of graded Poisson algebras
\[
 \gr\A\simeq A:=\C[\overline\Om]
\]
via the identification of $\g$ with $\g^*$ by $\kappa$
\cite[Theorem~3.6]{chy}.

In a joint paper with He, we
solved the problem in
type~$A$ (see~\cite[Theorem~3]{yh}).  
Here $a_i=1$ for all $i$, so the Hamiltonians are the linear
functions $f_{1,i}(x)=\kappa(x,h_{\omega_i})$, where $h_{\omega_i}\in\h$
is the $\kappa$-dual of $\omega_i$. Their lifts
\[
 H_i^{(1)}=q_\zeta(h_{\omega_i})\qquad(1\le i\le\ell)
\]
commute because $\h$ is abelian.

We now solve the problem in the remaining types. Let $\beta:\Sym\g\to U$
denote PBW symmetrization and let $P_i^{(d)}\in\Sym^d\g$ correspond
under $\kappa$ to the polynomial $f_{d,i}$ on $\g$.

\begin{theorem}\label{thm:quantum-integrable-systems}
Let $\g$ be a complex simple Lie algebra of type other than $A$.
For $1\le i\le\ell$ and $1\le d\le a_i$, set
\[
 H_i^{(d)}=
 \begin{cases}
  q\bigl(\beta(P_i^{(d)})\bigr),& d\le3,\\[3pt]
  q\bigl(\widetilde H_i^{(d)}\bigr),& d\ge4,
 \end{cases}
\]
where $\widetilde H_i^{(d)}$ is given in Definition~\ref{def:quantum-lift}.
Then
\[
 [H_i^{(d)},H_j^{(e)}]=0,\qquad \gr H_i^{(d)}=f_{d,i}
\]
for all admissible indices $(i,d)$ and $(j,e)$. In particular, the
elements $H_i^{(d)}$ form a complete quantum integrable system in $U/J$.
\end{theorem}

\begin{table}[!htb]
\centering
\small
\setlength{\captionindent}{0pt}
\setlength{\belowcaptionskip}{0pt}
\setlength{\tabcolsep}{5pt}
\begin{tabular*}{.47\linewidth}[t]{@{\extracolsep{\fill}}clcc@{}}
\toprule
Type & $(a_1,\ldots,a_\ell)$ & Total & Degree $\ge4$\\
\midrule
$A_\ell$ & $(\underbrace{1,\ldots,1}_{\ell})$ & $\ell$ & $0$\\
$B_\ell$ & $(1,\underbrace{2,\ldots,2}_{\ell-2},1)$ & $2\ell-2$ & $0$\\
$C_\ell$ & $(\underbrace{1,\ldots,1}_{\ell})$ & $\ell$ & $0$\\
$D_\ell$ & $(1,\underbrace{2,\ldots,2}_{\ell-3},1,1)$ & $2\ell-3$ & $0$\\
\bottomrule
\end{tabular*}\hfill%
\begin{tabular*}{.47\linewidth}[t]{@{\extracolsep{\fill}}clcc@{}}
\toprule
Type & $(a_1,\ldots,a_\ell)$ & Total & Degree $\ge4$\\
\midrule
$G_2$ & $(1,2)$ & $3$ & $0$\\[9pt]
$F_4$ & $(2,3,2,1)$ & $8$ & $0$\\[9pt]
$E_6$ & $(1,2,2,3,2,1)$ & $11$ & $0$\\[9pt]
$E_7$ & $(2,2,3,4,3,2,1)$ & $17$ & $1$\\[9pt]
$E_8$ & $(2,3,4,6,5,4,3,2)$ & $29$ & $7$\\
\bottomrule
\end{tabular*}
\par\medskip
\caption{\small Degrees and numbers of the classical Hamiltonians (here we use Bourbaki's numbering).}
\label{tab:selected-degree-bounds}
\end{table}

Since $\theta$ is long, $a_i$ is the coefficient of $\alpha_i$ in
$\theta$ multiplied by $(\alpha_i,\alpha_i)/2$.
In type $G_2$, node $1$ is short and node $2$ is long. In type $F_4$,
nodes $1,2$ are long and nodes $3,4$ are short.We take $\ell\ge2$ in types $B$ and $C$ and $\ell\ge4$
in type $D$. 

The last column counts the Hamiltonians of degree at least four.
PBW symmetrization gives the entire system in types $A,B,C,D,G_2,F_4$
and $E_6$. In type $E_7$, only the quartic at node $4$ uses the second
formula in Theorem~\ref{thm:quantum-integrable-systems}. In type $E_8$,
we use it for four quartics, two quintics and one sextic.

\subsection{PBW symmetrization and low-degree commutativity}
Poisson commutativity controls only the leading term of a commutator.
For the types in Theorem~\ref{thm:quantum-integrable-systems}, we use two
anti-involutions of $\A$ to control the lower filtration terms.

Let $x=q(\beta(P_i^{(d)}))$ and $y=q(\beta(P_j^{(e)}))$
with $1\le d\le a_i$ and $1\le e\le a_j$. Both have weight zero
for the adjoint action of $\h$. Since their classical limits Poisson
commute, $[x,y]\in F_{d+e-2}\A$. The principal anti-involution $\tau$
acts on $[x,y]$ by $(-1)^{d+e+1}$ and on $\gr_{d+e-2}\A$ by the
opposite sign. Hence
\[
 [x,y]\in(F_{d+e-3}\A)_0,
\]
where the subscript $0$ denotes the zero-weight subspace.
The contravariant anti-involution $\iota$ fixes $x$ and $y$, so
$\iota([x,y])=-[x,y]$. Since $\iota$ fixes $(F_2\A)_0$ pointwise,
Proposition~\ref{prop:low-degree-commutativity} gives
\[
 [x,y]=0\qquad\text{whenever }d+e\le5.
\]

In types $B,C,D,G_2,F_4$ and $E_6$, there is at most one cubic
Hamiltonian and all the others have degree at most two. The criterion
therefore covers every pair of distinct Hamiltonians. In types $E_7$
and $E_8$, it already leaves open the commutativity of two distinct
cubic lifts. We treat these pairs and the higher degrees together by
reconstructing the entire family from quadratic and linear elements.

\subsection{Reconstruction in types \texorpdfstring{$E_7$ and $E_8$}{E7 and E8}}
Let $n=(n_{ij})$ be the Cartan matrix. We write $j\sim i$ if nodes
$i$ and $j$ are adjacent, so that $n_{ij}=-1$.

\subsubsection{Classical reconstruction}
For $x\in\overline\Om$, consider the generating series
\begin{equation}\label{eq:classical-hamiltonian-series}
 A_i(z)(x)=\langle v^i,\exp(z^{-1}\pi_i(x))v_i\rangle
 =1+\sum_{d=1}^{a_i}\frac{f_{d,i}(x)}{d!}z^{-d}.
\end{equation}
We recover all its coefficients by taking iterated Poisson brackets
with the quadratic functions
\[
 t_i=-\tfrac12\sum_j n_{ij}\bigl(f_{2,j}-f_{1,j}^2\bigr).
\]
For $u\in\g$, let $\kappa(u)$ denote the linear function $x\mapsto\kappa(x,u)$.
With the simple root vectors $E_{i,0},F_{i,0}$ of Section~\ref{sec:setup}, set
\[
 x_{i,0}=\kappa(E_{i,0}),\qquad
 x_{i,r+1}=\tfrac12\{t_i,x_{i,r}\},\qquad
 k_{i,r}=\{x_{i,r},\kappa(F_{i,0})\}\qquad(r\ge0).
\]
The key identity, proved in Lemma~\ref{lem:classical-reconstruction}, is
\[
 1+\sum_{r\ge0}k_{i,r}z^{-(r+1)}
 =\frac{\prod_{j\sim i}A_j(-z)}{A_i(-z)^2}
 =\prod_j A_j(-z)^{-n_{ij}}.
\]
To prove this identity, we evaluate the coefficients of the classical
Cartan series in \cite[Theorem~3.9]{kwwy} at the loop $g=\exp(-z^{-1}x)$.
Since $\langle v^j,gv_j\rangle=A_j(-z)(x)$, this gives the product on
the right. By Lemma~\ref{lem:classical-poisson-map}, the map
$x\mapsto\exp(-z^{-1}x)$ is Poisson with our choice of sign and
invariant form. Pulling back the Poisson relations for the Yangian
generators, we identify the coefficient of $z^{-(r+1)}$ in this
product with $k_{i,r}$.

Taking formal logarithms gives a linear system with matrix $-n$
for the series $\log A_i(-z)$. Inverting this matrix and exponentiating
recovers the $A_i(-z)$ and hence all the classical Hamiltonians.

\subsubsection{Quantum reconstruction}
We replace the Poisson brackets by commutators in $U$.
To lift each $t_i$, we set
\[
 T_i=-\tfrac12\sum_j n_{ij}
       \bigl(\beta(P_j^{(2)})-h_{\omega_j}^2\bigr)
\]
and define, for $r\ge0$,
\[
 E_{i,r}=2^{-r}(\ad T_i)^r E_{i,0},\qquad
 F_{i,r}=(-2)^{-r}(\ad T_i)^r F_{i,0},\qquad
 K_{i,r}=[E_{i,r},F_{i,0}].
\]
We collect the $K_{i,r}$ in the series
\begin{equation}\label{eq:K-series}
 K_i(z)=1+\sum_{r\ge0}K_{i,r}z^{-(r+1)}\in U[[z^{-1}]].
\end{equation}
For $1\le d\le a_i$, the quantum lifts in $U/J$ satisfy
\begin{equation}\label{eq:intro-construction}
 q(\widetilde H_i^{(d)})=(-1)^d d!\,[z^{-d}]
 \prod_{j=1}^{\ell}q(K_j(z))^{-(n^{-1})_{ij}}.
\end{equation}
Here $[z^{-d}]$ extracts the coefficient of $z^{-d}$, and $q$ acts
coefficientwise. In $U$ we define $\widetilde H_i^{(d)}$ using the
exponential of a sum of formal logarithms (Definition~\ref{def:quantum-lift}).
This allows us to identify the classical limits in
Proposition~\ref{prop:quantum-lift-principal-symbol} before proving
that the $q(K_{j,r})$ commute. Their commutativity then gives the
product formula \eqref{eq:intro-construction}
(Remark~\ref{rem:quantum-product-expression}).

In Proposition~\ref{prop:yangian-current-identification}, we construct
a surjective algebra homomorphism $\rho_0:Y(\g)\to U/J$ from the
Yangian at $\hbar=1$ such that $\rho_0(h_{i,r})=q(K_{i,r})$ for all
nodes $i$ and $r\ge0$. Since the Cartan generators $h_{i,r}$ commute
pairwise, so do their images $q(K_{i,r})$. Hence the lifts in
\eqref{eq:intro-construction} commute pairwise.

For $1\le d\le\min(2,a_i)$, we have
$\widetilde H_i^{(d)}=\beta(P_i^{(d)})$ in $U$.
In degree three, Proposition~\ref{prop:cubic-difference-in-Cartan}
gives
\[
 q(\widetilde H_i^{(3)})-q(\beta(P_i^{(3)}))\in q(\h)
 \qquad(a_i\ge3).
\]
Since all the lifts commute with $q(\h)$ and $q(\h)$ is abelian,
the lifts still commute pairwise if we replace each
$q(\widetilde H_i^{(3)})$ by $q(\beta(P_i^{(3)}))$. This explains the choice
of Hamiltonians in Theorem~\ref{thm:quantum-integrable-systems}.



\subsection{Organization of the paper}

The rest of the paper is organized as follows.
Section~\ref{sec:setup} treats the filtration and involutions of $\A$.
Section~\ref{sec:low} proves the low-degree criterion and
Theorem~\ref{thm:quantum-integrable-systems} in types $B,C,D,G_2,F_4,E_6$.
Section~\ref{sec:orthogonal} gives another set of generators for the
algebra of Hamiltonians in types $B$ and $D$ and directly proves 
that the Hamiltonians commute in $U/J$.
Sections~\ref{sec:classical-reconstruction} and~\ref{sec:quantum-reconstruction}
develop the classical and quantum reconstructions for $E_7$ and $E_8$.
In Section~\ref{sec:K-commutativity}, we construct $\rho_0$ and use it
to prove Theorem~\ref{thm:K-commutativity}. This completes the proof
of Theorem~\ref{thm:quantum-integrable-systems}.

\begin{ack}
I would like to thank Xiaojun Chen and Weiqiang He for their helpful communications.
\end{ack}

\section{Filtered quantization and symmetry}\label{sec:setup}
From now on, we assume that $\g$
is not of type $A$. Write $\Delta$ for the root
system and $\Delta^+$ for the chosen positive roots. We follow the
root-vector conventions of \cite[Notation~3.1]{chy}
with our normalization of $\kappa$.
The Killing form is
$\kappa_{\mathrm{Kill}}(x,y)=\tr(\ad x\,\ad y)=2h^\vee \kappa(x,y)$.
For $\lambda\in\h^*$, let $h_\lambda\in\h$ be determined by
\[
 \kappa(h_\lambda,h)=\lambda(h)\qquad(h\in\h).
\]
Fix Chevalley generators $x_{\alpha_i},y_{\alpha_i},\alpha_i^\vee$.
Let $c$ be the Chevalley involution with $c(x_{\alpha_i})=-y_{\alpha_i}$
and $c(h)=-h$ for $h\in\h$.
For each nonsimple positive root $\alpha$, choose root vectors
$x_\alpha\in\g_\alpha$ and $y_\alpha\in\g_{-\alpha}$ satisfying
$[x_\alpha,y_\alpha]=\alpha^\vee$ and $c(x_\alpha)=-y_\alpha$.
Put $X_\alpha=x_\alpha$ and $Y_\alpha=\frac{(\alpha,\alpha)}{2}y_\alpha$
for every $\alpha\in\Delta^+$. Invariance gives
\[
 \kappa(X_\alpha,Y_\alpha)=1,\qquad
 [X_\alpha,Y_\alpha]=h_\alpha=\frac{(\alpha,\alpha)}{2}\alpha^\vee.
\]
Set $h_i=h_{\alpha_i}$. In simply-laced types, $h_i=\alpha_i^\vee$.
For the recursive construction, set $E_{i,0}=X_{\alpha_i}$ and
$F_{i,0}=\frac{2}{(\alpha_i,\alpha_i)}Y_{\alpha_i}$, so that
$[E_{i,0},F_{i,0}]=\alpha_i^\vee$.
In types $E_7$ and $E_8$, we have $E_{i,0}=X_{\alpha_i}$ and
$F_{i,0}=Y_{\alpha_i}$.
The form $\kappa$ identifies $\g$ with its dual by sending $a$ to the
linear function $\kappa(a):x\mapsto \kappa(x,a)$. We use the notation $\kappa$
for the multiplicative extension of this identification, given by
\[
 \kappa:\Sym\g\xrightarrow{\sim}\C[\g],\qquad
 \kappa(u_1\cdots u_m)(x)=\prod_{p=1}^m \kappa(x,u_p).
\]
Thus $\kappa(x,a)$ is a scalar pairing, whereas $\kappa(P)$ for $P\in\Sym\g$
is a polynomial function. Here $\kappa^{-1}$ refers to the inverse of this
algebra isomorphism.
Choose $\kappa$-dual bases $(u_a)$ and $(u^a)$ of $\g$.

For $x\in\Om$, the tangent space is $T_x\Om=[\g,x]$. Under the
identification by $\kappa$, the Kirillov--Kostant--Souriau (KKS) symplectic
form \cite[Sections~1.2--1.3]{kirillov-orbits} is given by
\[
 \omega_x([u,x],[v,x])=\kappa(x,[u,v])\qquad(u,v\in\g).
\]
For each regular function $f$ on $\Om$, define its Hamiltonian vector
field $X_f$ by $\omega(X_f,-)=df$. Set $\{f,g\}=\omega(X_f,X_g)$ for
regular functions $f,g$ on $\Om$.
By invariance of $\kappa$, for $a,u\in\g$ we have
\[
 d(\kappa(a))_x([u,x])=\kappa([u,x],a)=\kappa(x,[a,u])=\omega_x([a,x],[u,x]).
\]
Thus $X_{\kappa(a)}(x)=[a,x]$, and
\[
 \{f,\kappa(a)\}(x)=df_x([a,x]).
\]
In particular, the bracket of two linear functions is
\begin{equation}\label{eq:kks}
 \{\kappa(a),\kappa(b)\}=\kappa([a,b]).
\end{equation}
The Lie--Poisson bracket on $\C[\g]$ is determined by \eqref{eq:kks}
and the Leibniz rule. For $a\in\g$, the derivation $f\mapsto\{f,\kappa(a)\}$
differentiates $f$ along the vector field $x\mapsto[a,x]$. It therefore
preserves the vanishing ideal of the adjoint-invariant closed set
$\overline\Om$. Since the $\kappa(a)$
generate $\C[\g]$, this is a Poisson ideal. The bracket induced on
$\C[\overline\Om]$ agrees with the KKS bracket on $\Om$.
We also write $\kappa(a)$ for the restriction of the linear function to
$\overline\Om$.

For a dominant integral weight $\lambda$, write $V(\lambda)$ for the
irreducible $\g$-module of highest weight $\lambda$.
Put $V_i=V(\omega_i)$ and extend $\pi_i$ to $U$.
For $a\in U$ and $v\in V_i$, write $av=\pi_i(a)v$ and
$v^i a=v^i\circ\pi_i(a)$.
For $d\ge1$, set
\begingroup
\begin{equation}\label{eq:classical-hamiltonian-polynomial}
 f_{d,i}(x)=\langle v^i,\pi_i(x)^dv_i\rangle,\qquad
 P_i^{(d)}=\kappa^{-1}f_{d,i}\in\Sym^d\g.
\end{equation}
\endgroup
Here $f_{d,i}$ denotes the polynomial on $\g$.
For $d=1$, we have $f_{1,i}=\kappa(h_{\omega_i})$ and $P_i^{(1)}=h_{\omega_i}$.

\begin{definition}[Filtered quantization]\label{def:filtered}
A filtered quantization of a graded Poisson algebra $A$ with bracket
of degree $-1$ is a filtered associative algebra $\A$ such that
$[F_p\A,F_q\A]\subseteq F_{p+q-1}\A$ and $\gr\A\simeq A$ as graded
Poisson algebras. The bracket on $\gr\A$ is induced by commutators,
as in \eqref{eq:induced-poisson-bracket}.
\end{definition}

Let $I(\overline\Om)\subseteq\C[\g]$ be the ideal of polynomials
vanishing on $\overline\Om$, and set
\[
 I=\kappa^{-1}\!\bigl(I(\overline\Om)\bigr)\subseteq\Sym\g.
\]
For $m\ge0$, let $F_mU$ be the span of products of at most $m$
elements of $\g$, including the empty product $1$. Set $F_mU=0$ for
$m<0$. This PBW filtration induces the quotient filtration
$F_m\A=q(F_mU)$.
In identities in $\A$, we often write an element of $U$ for its
image under $q$. The associated graded ideal of $J$ is
\[
 \gr J=\bigoplus_{m\ge0}\frac{J\cap F_mU}{J\cap F_{m-1}U}
 \ \subseteq\ \gr U\simeq\Sym\g.
\]
The associated variety of $J$ is the common zero locus of $\gr J$
in $\g^*$, identified with $\g$ by $\kappa$. For the Joseph ideal we
have $\gr J=I$ by \cite[Theorem~3.6(2)]{chy}.
The map $\kappa$ followed by restriction to $\overline\Om$ therefore
induces an isomorphism $\gr\A\simeq A$ of graded Poisson algebras.
It identifies $F_m\A/F_{m-1}\A$ with $A_m$, the space of homogeneous
functions of degree $m$ in $A=\bigoplus_{m\ge0}A_m$.
The span of $\Om$ is a nonzero ideal in $\g$ and thus equals $\g$.
Hence $I\cap(\C\oplus\g)=\{0\}$ and $J\cap F_1U=\{0\}$.
As in \cite[Example~3.5]{chy}, the PBW symmetrization map
$\beta:\Sym\g\to U$ is given by
\[
 \beta(u_1\cdots u_d)
 =\frac1{d!}\sum_{\sigma\in\mathfrak S_d}
 u_{\sigma(1)}\cdots u_{\sigma(d)}
 \qquad(u_1,\ldots,u_d\in\g).
\]
In particular, for $x,y\in\g$,
\begin{equation*}
 2\beta(xy)=xy+yx,
 \qquad xy\text{ on the left belongs to }\Sym^2\g.
\end{equation*}

For every $d\ge1$, we have $q(\beta(P_i^{(d)}))\in F_d\A$ and,
under $\gr_d\A\simeq A_d$,
\begin{equation}\label{eq:pbw-classical-limit}
 q(\beta(P_i^{(d)}))+F_{d-1}\A
 =f_{d,i}|_{\overline\Om}.
\end{equation}
For $1\le d\le a_i$, this restriction is nonzero because the selected
functions are algebraically independent by \cite[Theorem~1.1(2)]{tu}.
For $0\ne a\in\A$ of filtration degree $m$, its \emph{classical limit} is
\[
 \gr a:=a+F_{m-1}\A\in\gr_m\A
\]
with the same convention in $U$. For $a\in F_d\A$, the coset
$a+F_{d-1}\A$ in $\gr_d\A$ is zero if $a\in F_{d-1}\A$ and
equals $\gr a$ otherwise.
In particular, $\gr H_i^{(d)}=f_{d,i}\ne0$ also gives the filtration
degree $d$ of $H_i^{(d)}$.

A complete quantum integrable system on a $2N$-dimensional symplectic
variety consists of $N$ commuting elements of a filtered quantization
whose classical limits are algebraically independent and Poisson commute.

The weight decomposition for the adjoint action of $\h$ is compatible
with the PBW filtration. For $\xi\in\h^*$, put
\[
 \A_\xi=\{a\in\A:[h,a]=\xi(h)a\text{ for every }h\in\h\},
 \qquad (F_m\A)_\xi=F_m\A\cap\A_\xi.
\]
We use the same notation in $U$.

For $h\in\h$, we have $hv_i=\omega_i(h)v_i$ and $v^i h=\omega_i(h)v^i$.
Thus \eqref{eq:classical-hamiltonian-polynomial} gives
\[
 (df_{d,i})_x([h,x])
 =\langle v^i,[\pi_i(h),\pi_i(x)^d]v_i\rangle=0
 \qquad(x\in\g).
\]
Since $\kappa^{-1}$ and $\beta$ are $\g$-module homomorphisms,
$\beta(P_i^{(d)})$ has weight zero in $U$, as does its image in $\A$.

Under the PBW identification \cite[Section~17.3]{humphreys},
\eqref{eq:kks} and the Leibniz rule give
\begin{equation}\label{eq:induced-poisson-bracket}
 [x,y]+F_{d+e-2}\A
 =\{x+F_{d-1}\A,\ y+F_{e-1}\A\}
 \quad(x\in F_d\A,\ y\in F_e\A).
\end{equation}

\subsection{The Joseph ideal}\label{subsec:joseph-ideal}
Let $I_2=I\cap\Sym^2\g$. For the $\kappa$-dual bases $u_a,u^a$, put
\[
 b=\sum_a u_a u^a\in\Sym^2\g,\qquad C=\beta(b)\in U.
\]
Thus $C$ is the quadratic Casimir element for $\kappa$.
By Kostant's decomposition \cite[Section~2]{gs},
\[
 \Sym^2\g=V(2\theta)\oplus I_2,\qquad I_2=W_2\oplus\C b.
\]
Following \cite[p.~640]{chy}, we write $W_2$ for the sum
of the nontrivial irreducible summands of $I_2$.
By Garfinkle's description of the Joseph ideal
\cite[Chapter~IV, \S6, and Chapter~V]{garfinkle}, in the form given in
\cite[Proposition~2.2]{gs}, $J$ is generated as a two-sided ideal by
$\beta(W_2)$ and $C-c_J$, where $c_J$ is the scalar
determined by $q(C)=c_J$.

In types $D,E_6,E_7,E_8$, it suffices to take $C-c_J$ and the
symmetrization of one nonzero lowest-weight vector from each
irreducible summand of $W_2$ \cite[Proposition~3.14 and Theorem~3.17]{chy}.
Indeed, each such vector generates its summand under the adjoint action,
$\beta$ is $\g$-equivariant, and two-sided ideals are stable under commutators.

\subsection{Involutions and quadratic Hamiltonians}
The principal anti-involution $\tau$ of $U$ is determined by
\[
 \tau(a)=-a\quad(a\in\g),\qquad \tau(uv)=\tau(v)\tau(u).
\]
The Chevalley involution $c$ extends to an automorphism of $U$ and
acts on the chosen $\kappa$-dual root vectors by
\[
 c(X_\alpha)=-\frac{2}{(\alpha,\alpha)}Y_\alpha,\qquad
 c(Y_\alpha)=-\frac{(\alpha,\alpha)}{2} X_\alpha.
\]
Both maps are involutive and preserve the PBW filtration. They commute
on $\g$ and hence on $U$. Their composition $\iota:=\tau\circ c=c\circ\tau$
is the standard contravariant anti-involution of $U$ and satisfies
$\iota(a)=-c(a)$ for $a\in\g$. Thus for $\alpha\in\Delta^+$ and $h\in\h$,
\[
 \iota(X_\alpha)=\frac{2}{(\alpha,\alpha)}Y_\alpha,\qquad
 \iota(Y_\alpha)=\frac{(\alpha,\alpha)}{2}X_\alpha,\qquad
 \iota(h)=h.
\]
On $\Sym\g$, we also write $c$ for the algebra automorphism
extending $c|_{\g}$.

\begin{lemma}\label{lem:J-stability}
The Joseph ideal $J$ satisfies
\[
 \tau(J)=c(J)=\iota(J)=J.
\]
Consequently $c,\tau,\iota$ descend to the quotient algebra $\A$.
\end{lemma}

\begin{proof}
By \cite[proof of Proposition~3.1]{ab}, $\tau(J)=J$.
The isomorphism $U/c(J)\simeq U/J$ shows that $c(J)$ is completely
prime. Since $c$ preserves the PBW filtration and the unique minimal
nonzero nilpotent orbit, the associated variety of $c(J)$ is
$\overline\Om$. Hence $c(J)=J$ by \cite[Theorem~3.1]{gs}.
Since $\iota=\tau\circ c$, we also have $\iota(J)=J$.
\end{proof}

We use the same notation for the induced maps on $\A$.

\begin{lemma}\label{lem:H-involutions}
For every $i$ and $d\ge1$, in $U$ one has
\begin{equation*}
 \tau(\beta(P_i^{(d)}))=c(\beta(P_i^{(d)}))=(-1)^d\beta(P_i^{(d)}).
\end{equation*}
These identities also hold for the images in $\A$.
\end{lemma}
\begin{proof}
For $P\in\Sym^d\g$, we have $\tau(\beta(P))=(-1)^d\beta(P)$
because $\tau$ negates each factor and reversing the order permutes
the summands in the symmetrization.

Let $b_i$ be the symmetric contravariant form on $V_i$ induced
by the Shapovalov form \cite[Sections~3.14--3.15]{humphreysO},
normalized by $b_i(v_i,v_i)=1$. Thus
\[
 b_i(au,v)=b_i(u,\iota(a)v)\qquad(a\in U,\ u,v\in V_i).
\]
By the orthogonality of distinct weight spaces, we have $b_i(v_i,-)=v^i$.
Since $c(x)=-\iota(x)$ for $x\in\g$, we obtain
\begin{align*}
 f_{d,i}(c(x))
 &=(-1)^d b_i\bigl(v_i,\pi_i(\iota(x))^dv_i\bigr)\\
 &=(-1)^d b_i\bigl(\pi_i(x)^dv_i,v_i\bigr)
 =(-1)^d f_{d,i}(x).
\end{align*}
Here we used contravariance and then symmetry of $b_i$.
For the corresponding identity for generalized minors, see
\cite[(2.1), (2.15)]{fz}.

Since $c$ preserves $\kappa$, for $P\in\Sym\g$ we have
\[
 \kappa(c(P))(x)=\kappa(P)(c^{-1}(x))=\kappa(P)(c(x)).
\]
Since $\kappa(P_i^{(d)})=f_{d,i}$ and $\kappa$ is injective, we obtain
$c(P_i^{(d)})=(-1)^dP_i^{(d)}$. Applying PBW symmetrization, we have
\[
 c(\beta(P_i^{(d)}))=\beta(c(P_i^{(d)}))=(-1)^d\beta(P_i^{(d)})
 \qquad\text{in }U.
\]
Both identities descend to $\A$ because $\tau$ and $c$ preserve $J$
by Lemma~\ref{lem:J-stability}.
\end{proof}

\begin{lemma}\label{lem:involutions-pbw}
The action of $\tau$ on $\gr_m\A$ is multiplication by $(-1)^m$.
The restriction of $\iota$ to $(F_2\A)_0$ is the identity.
\end{lemma}
\begin{proof}
For $x_1,\ldots,x_m\in\g$, since $\gr\A$ is commutativite, we have
\[
 \tau(q(x_1\cdots x_m))=(-1)^m q(x_m\cdots x_1)
 \equiv(-1)^m q(x_1\cdots x_m)\pmod{F_{m-1}\A}.
\]
The images of the products $q(x_1\cdots x_m)$ span $\gr_m\A$.

The space $(F_2U)_0$ is spanned by $1$, $h$, $\beta(hh')$, and
$\beta(X_\alpha Y_\alpha)$ for $h,h'\in\h$ and $\alpha\in\Delta^+$.
The anti-involution $\iota$ fixes $\h$ pointwise and satisfies
$\iota(\beta(X_\alpha Y_\alpha))=\beta(X_\alpha Y_\alpha)$.
Since $q:F_2U\to F_2\A$ is surjective and respects the weight
decompositions, the images of the listed elements span $(F_2\A)_0$.
\end{proof}

We next express the quadratic quantum Hamiltonians $\beta(P_i^{(2)})$
in terms of the spanning set of $(F_2U)_0$ used in the proof
of Lemma~\ref{lem:involutions-pbw}.

\begin{proposition}\label{prop:general-quadratic}
For a complex simple Lie algebra $\g$ and a fundamental weight
$\omega_i$, we have
\begin{align}
 P_i^{(2)}&=h_{\omega_i}^2+
 \sum_{\alpha\in\Delta^+}(\omega_i,\alpha) X_\alpha Y_\alpha
       &&\text{in }\Sym^2\g,\label{eq:general-P2}\\
 \beta(P_i^{(2)})&=h_{\omega_i}^2+
 \sum_{\alpha\in\Delta^+}(\omega_i,\alpha)
       \beta(X_\alpha Y_\alpha)
       &&\text{in }U(\g).\label{eq:general-H2}
\end{align}
\end{proposition}
\begin{proof}
In the expansion of $\langle v^i,\pi_i(x)^2v_i\rangle$, the contribution
of the $\kappa$-dual root vectors $X_\alpha,Y_\alpha$ is determined by
\begingroup
\[
 \langle v^i,X_\alpha Y_\alpha v_i\rangle
 =\omega_i(h_\alpha)=(\omega_i,\alpha),
 \qquad \langle v^i,Y_\alpha X_\alpha v_i\rangle=0.
\]
\endgroup
By weight considerations, only products of two Cartan elements
or of root vectors of opposite weights can contribute to
$\langle v^i,\pi_i(x)^2v_i\rangle$.
The Cartan terms sum to $\kappa(x,h_{\omega_i})^2$.
Applying $\kappa^{-1}$ to the resulting polynomial in $x$,
we obtain \eqref{eq:general-P2}.
Applying $\beta$ proves \eqref{eq:general-H2}.
\end{proof}
\section{The low-degree systems}\label{sec:low}
We use the involutions of Section~\ref{sec:setup} to prove that
the symmetrized quadratic Hamiltonians commute in $\A$ with one
another and with the symmetrized cubic Hamiltonians.
\begin{proposition}\label{prop:low-degree-commutativity}
Let $x\in(F_d\A)_0$ and $y\in(F_e\A)_0$, where $d,e\ge1$.
Suppose the classes $x+F_{d-1}\A\in\gr_d\A$ and
$y+F_{e-1}\A\in\gr_e\A$ Poisson commute and that
\[
 \tau(x)=c(x)=(-1)^dx,\qquad \tau(y)=c(y)=(-1)^ey.
\]
Then
\begin{equation}\label{eq:commutator-filtration-bound}
 [x,y]\in(F_{d+e-3}\A)_0.
\end{equation}
If $d+e-3\le2$, then $[x,y]=0$.
\end{proposition}
\begin{proof}
Let $a=[x,y]$ and $m=d+e-2$. By \eqref{eq:induced-poisson-bracket}
and the Poisson commutativity hypothesis,
\[
 a+F_m\A=\{x+F_{d-1}\A,\,y+F_{e-1}\A\}=0
 \qquad\text{in }\gr_{m+1}\A.
\]
Thus $a\in F_m\A$. Since $\tau$ reverses products, the parity
assumptions on $x$ and $y$ give
\[
 \tau(a)=-[\tau(x),\tau(y)]
        =-[(-1)^d x,(-1)^e y]=(-1)^{d+e+1}a.
\]
Let $\bar a=a+F_{m-1}\A\in\gr_m\A$. Since $\tau$ preserves the filtration,
$\tau(\bar a)=\tau(a)+F_{m-1}\A=(-1)^{d+e+1}\bar a$.
Lemma~\ref{lem:involutions-pbw} yields $\tau(\bar a)=(-1)^m\bar a$.
Since $d+e+1=m+3$, the signs are opposite. Thus $\bar a=0$ and
$a\in F_{m-1}\A=F_{d+e-3}\A$. As $x$ and $y$ have weight zero,
so does $a$, proving \eqref{eq:commutator-filtration-bound}.

The parity assumptions give $\iota(x)=x$ and $\iota(y)=y$. Thus
$\iota(a)=-a$, since $\iota$ reverses products. If $d+e-3\le2$,
then $a\in(F_2\A)_0$, which $\iota$ fixes pointwise by
Lemma~\ref{lem:involutions-pbw}. Hence $a=0$.
\end{proof}

For $1\le d\le a_i$, the lifts $q(\beta(P_i^{(d)}))$ have weight zero
and satisfy the parity identities of Lemma~\ref{lem:H-involutions}.
Their classical limits $f_{d,i}$ Poisson commute by
\cite[Theorem~1.1(2)]{tu}. Applying Proposition~\ref{prop:low-degree-commutativity}
with $(d,e)=(2,2)$ or $(3,2)$, we have
\[
 [q(\beta(P_i^{(d)})),q(\beta(P_j^{(2)}))]=0
 \qquad(d\in\{2,3\},\ d\le a_i,\ 2\le a_j).
\]

\begin{corollary}\label{cor:low-degree-quantizations}
In types $B,C,D,G_2,F_4,E_6$, the elements
$H_i^{(d)}=q(\beta(P_i^{(d)}))$, $1\le d\le a_i$, form a complete
quantum integrable system in $\A$ with $\gr H_i^{(d)}=f_{d,i}$.
\end{corollary}
\begin{proof}
By Table~\ref{tab:selected-degree-bounds}, in each of these types
we have $a_i\le3$ for all $i$, with equality for at most one $i$.
Thus $d+e\le5$ for any two distinct Hamiltonians
$H_i^{(d)}$ and $H_j^{(e)}$.
By Proposition~\ref{prop:low-degree-commutativity},
these Hamiltonians commute pairwise.
By \cite[Theorem~1.1(2)]{tu}, their classical limits
$f_{d,i}$ form a complete integrable system on $\Om$.
Hence the $H_i^{(d)}$ form a complete quantum integrable
system~in~$\A$.
\end{proof}
This proves Theorem~\ref{thm:quantum-integrable-systems} in the six
types of Corollary~\ref{cor:low-degree-quantizations}.
In type $C$, we have $\theta^\vee=\sum_{i=1}^\ell\alpha_i^\vee$,
so all $a_i=1$ and the representatives $h_{\omega_i}$ commute in $U(\h)$.

\section{Commutators in the Joseph ideal for types \texorpdfstring{$B$ and $D$}{B and D}}\label{sec:orthogonal}

In types $B$ and $D$, every nonlinear Hamiltonian in
Corollary~\ref{cor:low-degree-quantizations} is quadratic.
Following a suggestion of Tu~\cite[Section~4.2]{tu}, we use quadratic
relations in the Joseph ideal to show directly that these Hamiltonians
commute in $U/J$.

Let $\g=\mathfrak{so}_M$, with $M=2\ell+1$ in type $B_\ell$ and
$M=2\ell$ in type $D_\ell$. We use $\kappa(x,y)=\tfrac12\tr(xy)$
and the standard orthonormal basis $\varepsilon_1,\ldots,\varepsilon_\ell$
of $\h^*$. The positive roots are $\varepsilon_a\pm\varepsilon_b$
for $a<b$, together with the short roots $\varepsilon_a$ in type $B$.
For $1\le k\le\ell$, put
\[
 Z_k=\sum_{a=1}^k h_{\varepsilon_a},\qquad
 \Sigma_k=\sum_{1\le a<b\le k}
 Y_{\varepsilon_a+\varepsilon_b}X_{\varepsilon_a+\varepsilon_b}.
\]
For each positive root $\alpha$, the product $Y_\alpha X_\alpha$
is independent of the choice of $\kappa$-dual root vectors.
We show that the $q(\Sigma_k)$ with $a_k=2$, together with $q(\h)$,
generate the algebra of Hamiltonians.
For all $2\le i<j\le\ell$, formula~\eqref{eq:orth-comm} expresses
$[\Sigma_i,\Sigma_j]$ in $U$ as a sum of products, each with a factor
in $J\cap F_2U$.

\subsection{The quadratic Hamiltonians in \texorpdfstring{$U/J$}{U/J}}

For $a_k=2$, we have $h_{\omega_k}=Z_k$. In \eqref{eq:general-P2},
the coefficient of $X_\alpha Y_\alpha$ is then $\alpha(Z_k)$.
To isolate the roots occurring in $\Sigma_k$, we compare this
coefficient with $\alpha(Z_k)^2$. The latter occurs in a quadratic
relation obtained from the Casimir operator.

Let $C_2^{\mathrm{ad}}=\sum_\nu(\ad u_\nu)(\ad u^\nu)$ act on $\Sym^2\g$
and set
\[
 \Psi=(M-1)\mathrm{Id}-\tfrac14 C_2^{\mathrm{ad}}.
\]
For $Z_k^2$ we adapt the Casimir calculation in the proof of
\cite[Lemma~4.22]{chy} to include the short roots of type $B$.
We work on all of $\Sym^2\g$ because the commutator formula also
requires quadratic relations of nonzero weight.

\begin{lemma}\label{lem:orth-casimir}
For $x,y\in\g$, we have
\begin{align}
 \Psi(xy)&=xy-\tfrac12\sum_\nu [u_\nu,x][u^\nu,y]\in I_2,
 \label{eq:orth-Psi}\\
 q(\beta(\Psi(xy)))&=-\frac{M-4}{2}\kappa(x,y).
 \label{eq:orth-Psi-quotient}
\end{align}
\end{lemma}
\begin{proof}
Write $\rho$ for the half-sum of the positive roots.
Since $\theta=\varepsilon_1+\varepsilon_2$ and
$(\rho,\theta)=M-3$, the Casimir eigenvalues on $\g$ and $V(2\theta)$
are $(\theta,\theta+2\rho)=2(M-2)$ and
$(2\theta,2\theta+2\rho)=4(M-1)$, respectively.
Applying the Leibniz rule twice and using the symmetry of
$\sum_\nu u_\nu\otimes u^\nu$, we have
\[
 C_2^{\mathrm{ad}}(xy)
 =4(M-2)xy+2\sum_\nu[u_\nu,x][u^\nu,y].
\]
This gives the expression for $\Psi(xy)$ in \eqref{eq:orth-Psi}.
Since $\Psi$ annihilates $V(2\theta)$ and preserves $I_2$,
the decomposition $\Sym^2\g=V(2\theta)\oplus I_2$ of
Section~\ref{subsec:joseph-ideal} yields $\Psi(\Sym^2\g)\subseteq I_2$.

Write $\Psi(xy)=w+\lambda b$ with $w\in W_2$ and $\lambda\in\C$.
The invariant linear functional $uv\mapsto\kappa(u,v)$ on $\Sym^2\g$
vanishes on $W_2$ by Schur's lemma and takes the value $\dim\g$ on $b$.
By invariance it vanishes on $(\ad a)P$ for $a\in\g$ and $P\in\Sym^2\g$,
hence on the image of $C_2^{\mathrm{ad}}$.
Applying this functional to
$w+\lambda b=(M-1)xy-\tfrac14 C_2^{\mathrm{ad}}(xy)$, we obtain
\begin{equation}\label{eq:orth-Psi-scalar}
 \lambda\dim\g=(M-1)\kappa(x,y).
\end{equation}
Since $\beta(W_2)\subseteq J$ and $q(\beta(b))=c_J$, we have
$q(\beta(\Psi(xy)))=\lambda c_J$.
With $(\theta,\theta)=2$, the entries for $B_\ell$ and $D_\ell$ in
Premet's table~\cite[Theorem~6.1, p.~526]{premet} give
$c_J=-M(M-4)/4$. Using \eqref{eq:orth-Psi-scalar} and
$\dim\g=M(M-1)/2$, we obtain \eqref{eq:orth-Psi-quotient}.
\end{proof}

\begin{proposition}\label{prop:orthogonal-quadratic}
For $2\le k\le\ell-1$ in type $B_\ell$ and $2\le k\le\ell-2$
in type $D_\ell$, we have
\begin{equation}\label{eq:orthogonal-quadratic-Hamiltonian}
 H_k^{(2)}=q(\beta(P_k^{(2)}))
 =-2q(\Sigma_k)-(k-1)q(Z_k)-\frac{(M-4)k}{2}.
\end{equation}
Consequently,
\[
 \C[H_i^{(d)}\mid 1\le i\le\ell,\ 1\le d\le a_i]
 =\C[q(\h),\,q(\Sigma_k)\mid a_k=2].
\]
\end{proposition}
\begin{proof}
By Table~\ref{tab:selected-degree-bounds}, the indices $k$ in the
proposition are precisely those with $a_k=2$.
For each such $k$, $\omega_k=\varepsilon_1+\cdots+\varepsilon_k$.
We evaluate \eqref{eq:orth-Psi} using the $\kappa$-dual pairs
$(h_{\varepsilon_p},h_{\varepsilon_p})$ for $1\le p\le\ell$
and $(X_\alpha,Y_\alpha)$, $(Y_\alpha,X_\alpha)$ for $\alpha\in\Delta^+$.
For $x=y=Z_k$, the terms in the sum in \eqref{eq:orth-Psi}
with $u_\nu\in\h$ vanish because $[u_\nu,Z_k]=0$.
The pairs $(X_\alpha,Y_\alpha)$ and $(Y_\alpha,X_\alpha)$ contribute
$-\tfrac12\cdot 2[X_\alpha,Z_k][Y_\alpha,Z_k]
=\alpha(Z_k)^2X_\alpha Y_\alpha$ to $\Psi(Z_k^2)$.
This holds also for the short roots in type $B$, since
$\kappa(X_\alpha,Y_\alpha)=1$. Thus
\begin{equation}\label{eq:orth-Psi-Z}
 \Psi(Z_k^2)=Z_k^2+
 \sum_{\alpha\in\Delta^+}\alpha(Z_k)^2X_\alpha Y_\alpha.
\end{equation}
For every positive root, $\alpha(Z_k)\in\{0,1,2\}$.
The value $2$ occurs precisely for $\alpha=\varepsilon_a+\varepsilon_b$
with $1\le a<b\le k$. In particular, the short roots in type $B$
have value $0$ or $1$.
Subtracting \eqref{eq:general-P2} from \eqref{eq:orth-Psi-Z}, we obtain
\[
 \begin{aligned}
 \Psi(Z_k^2)-P_k^{(2)}
 &=\sum_{\alpha\in\Delta^+}
    \alpha(Z_k)(\alpha(Z_k)-1)X_\alpha Y_\alpha\\
 &=2\sum_{1\le a<b\le k}
 X_{\varepsilon_a+\varepsilon_b}Y_{\varepsilon_a+\varepsilon_b}.
 \end{aligned}
\]
Since $2\beta(X_\alpha Y_\alpha)=2Y_\alpha X_\alpha+h_\alpha$
and $\sum_{1\le a<b\le k}(h_{\varepsilon_a}+h_{\varepsilon_b})=(k-1)Z_k$,
we obtain
\[
 \beta(\Psi(Z_k^2))=\beta(P_k^{(2)})+2\Sigma_k+(k-1)Z_k.
\]
Applying $q$ and using \eqref{eq:orth-Psi-quotient} with
$\kappa(Z_k,Z_k)=k$ proves \eqref{eq:orthogonal-quadratic-Hamiltonian}.

The linear Hamiltonians $H_i^{(1)}=q(h_{\omega_i})$ span $q(\h)$.
For each $k$ with $a_k=2$, \eqref{eq:orthogonal-quadratic-Hamiltonian}
gives $H_k^{(2)}+2q(\Sigma_k)\in\C 1_\A+q(\h)$. Hence
\[
 \C[q(\h),H_k^{(2)}]=\C[q(\h),q(\Sigma_k)].
\]
This proves the equality of the two algebras, including the case
$B_2$, where both are $\C[q(\h)]$.
\end{proof}

\subsection{The commutators of the quadratic sums in \texorpdfstring{$U$}{U}}

We fix root vectors to compute the signs in the commutator formula.
On $\C^M$, take the ordered basis
$(e_1,\ldots,e_\ell,e_{\bar1},\ldots,e_{\bar\ell})$, followed by $e_0$
when $M$ is odd. For the split symmetric form, the only nonzero
pairings of basis vectors, up to symmetry, are
$(e_a,e_{\bar a})=1$ and, in odd dimension, $(e_0,e_0)=1$.
Write $e_{ab}$ for the matrix units. For the diagonal Cartan subalgebra,
$\varepsilon_a(h)=h_{aa}$ and
\[
 h_{\varepsilon_a}=e_{aa}-e_{\bar a\bar a},\qquad
 \kappa(h_{\varepsilon_a},h_{\varepsilon_b})=\delta_{ab}.
\]
For $1\le a<b\le\ell$, take
\begin{align*}
 X_{\varepsilon_a-\varepsilon_b}&=e_{ab}-e_{\bar b\bar a},&
 X_{\varepsilon_a+\varepsilon_b}&=e_{a\bar b}-e_{b\bar a},&
 Y_{\varepsilon_a\pm\varepsilon_b}&=X_{\varepsilon_a\pm\varepsilon_b}^{\mathrm T}.
\end{align*}
For the short roots $\varepsilon_a$ in type $B$, we take
\[
 X_{\varepsilon_a}=\sqrt2(e_{a0}-e_{0\bar a}),\qquad
 Y_{\varepsilon_a}=\tfrac12 X_{\varepsilon_a}^{\mathrm T}.
\]
Then $[X_\alpha,Y_\alpha]=h_\alpha$ and
$\kappa(X_\alpha,Y_\alpha)=1$ for all positive roots, as in
Section~\ref{sec:setup}. The Chevalley involution is $c(x)=-x^{\mathrm T}$.

Fix $a<b\le i<k\le j$ and put $\alpha=\varepsilon_a+\varepsilon_b$.
In $[\Sigma_i,\Sigma_j-\Sigma_i]$, the only terms involving $k$ that can
contribute to the commutator with $Y_\alpha X_\alpha$ come from the roots
$\varepsilon_a+\varepsilon_k$ and $\varepsilon_b+\varepsilon_k$.
The bracket of $Y_\alpha$ with either quadratic term has weight $-\alpha$.
To obtain a relation of this weight, we apply $\Psi$ to
$h_{\varepsilon_k}Y_\alpha$. In the sum in \eqref{eq:orth-Psi},
only roots $\gamma$ with $\gamma(h_{\varepsilon_k})\ne0$ can
contribute. Moreover, $h_{\varepsilon_k}$ commutes with both
$X_\alpha$ and $Y_\alpha$.

For $1\le a<b<k\le\ell$, we define
\begin{equation}\label{eq:q-orth}
 q_{abk}=h_{\varepsilon_k}Y_{\varepsilon_a+\varepsilon_b}
 +Y_{\varepsilon_a-\varepsilon_k}Y_{\varepsilon_b+\varepsilon_k}
 -Y_{\varepsilon_a+\varepsilon_k}Y_{\varepsilon_b-\varepsilon_k}
 \in\Sym^2\g.
\end{equation}
\Needspace{7\baselineskip}
\begin{lemma}\label{lem:orth-q}
For $1\le a<b<k\le\ell$ and $\alpha=\varepsilon_a+\varepsilon_b$, we have
\[
 \Psi(h_{\varepsilon_k}Y_\alpha)=q_{abk},\qquad
 R_{abk}:=\beta(q_{abk})\in J\cap F_2U.
\]
\end{lemma}
\begin{proof}
Using the dual bases in the proof of Proposition~\ref{prop:orthogonal-quadratic},
we obtain from \eqref{eq:orth-Psi}
\begin{equation}\label{eq:orth-Cas-expansion}
 \Psi(h_{\varepsilon_k}Y_\alpha)
 =h_{\varepsilon_k}Y_\alpha
   -\tfrac12\sum_\nu[u_\nu,h_{\varepsilon_k}][u^\nu,Y_\alpha].
\end{equation}
The first bracket vanishes unless $u_\nu$ is a root vector whose root
involves $k$. In type $B$, the short roots $\pm\varepsilon_k$ give zero
in the second bracket since neither $\varepsilon_k-\alpha$ nor
$-\varepsilon_k-\alpha$ is a root. If a long root $\gamma$ involves
$k$ but neither $a$ nor $b$, then $\gamma\pm\alpha$ each have four
nonzero coordinates, so neither is a root.

For each of the four remaining positive roots $\gamma$,
we have $[Y_\gamma,Y_\alpha]=0$ since $\gamma+\alpha$ is not a root.
Thus only the pair $(Y_\gamma,X_\gamma)$ contributes to the sum
in \eqref{eq:orth-Cas-expansion}, giving the term
$\gamma(h_{\varepsilon_k})Y_\gamma[X_\gamma,Y_\alpha]$.
We have
\[
\begin{array}{c|cccc}
 \gamma & \varepsilon_a-\varepsilon_k & \varepsilon_b+\varepsilon_k
        & \varepsilon_a+\varepsilon_k & \varepsilon_b-\varepsilon_k\\ \hline
 \gamma(h_{\varepsilon_k}) & -1 & 1 & 1 & -1\\
 {[X_\gamma,Y_\alpha]} & Y_{\varepsilon_b+\varepsilon_k}
 &-Y_{\varepsilon_a-\varepsilon_k}&Y_{\varepsilon_b-\varepsilon_k}
 &-Y_{\varepsilon_a+\varepsilon_k}
\end{array}
\]
Since the factors commute in $\Sym\g$, the four terms sum to
\[
 \sum_\nu[u_\nu,h_{\varepsilon_k}][u^\nu,Y_\alpha]
 =-2Y_{\varepsilon_a-\varepsilon_k}Y_{\varepsilon_b+\varepsilon_k}
  +2Y_{\varepsilon_a+\varepsilon_k}Y_{\varepsilon_b-\varepsilon_k}.
\]
Substitution in \eqref{eq:orth-Cas-expansion}, we have
$\Psi(h_{\varepsilon_k}Y_\alpha)=q_{abk}$.
As $\kappa(h_{\varepsilon_k},Y_\alpha)=0$,
\eqref{eq:orth-Psi-quotient} gives $q(R_{abk})=0$.
Thus $R_{abk}\in J\cap F_2U$.
\end{proof}

\begin{proposition}\label{prop:orth-comm}
For $2\le i<j\le\ell$,
\begin{equation}\label{eq:orth-comm}
[\Sigma_i,\Sigma_j]=\sum_{k=i+1}^{j}\sum_{1\le a<b\le i}
 \left(X_{\varepsilon_a+\varepsilon_b}R_{abk}
       -c(R_{abk})Y_{\varepsilon_a+\varepsilon_b}\right)\in J\cap F_3U.
\end{equation}
\end{proposition}
\begin{proof}
Write $[\Sigma_i,\Sigma_j]=[\Sigma_i,\Sigma_j-\Sigma_i]$.
Fix $1\le a<b\le i<k\le j$. For $1\le p<k$, using
$[e_{rs},e_{tu}]=\delta_{st}e_{ru}-\delta_{ur}e_{ts}$,
we obtain
\[
 \bigl[Y_{\varepsilon_a+\varepsilon_b}X_{\varepsilon_a+\varepsilon_b},
       Y_{\varepsilon_p+\varepsilon_k}X_{\varepsilon_p+\varepsilon_k}\bigr]=0
 \qquad\text{if }\{a,b\}\cap\{p,k\}=\varnothing.
\]
Since $k>i$, we need only consider the two terms with $p=a$ and $p=b$.
Put $\alpha=\varepsilon_a+\varepsilon_b$ and
$L=\sum_{p\in\{a,b\}}\beta(X_{\varepsilon_p+\varepsilon_k}Y_{\varepsilon_p+\varepsilon_k})$.
Since the products $Y_\gamma X_\gamma$ have weight zero and
$[X_\gamma,Y_\gamma]\in\h$ for every $\gamma\in\Delta^+$, we obtain
\[
 \Bigl[Y_\alpha X_\alpha,\sum_{p\in\{a,b\}}
 Y_{\varepsilon_p+\varepsilon_k}X_{\varepsilon_p+\varepsilon_k}\Bigr]
 =[X_\alpha Y_\alpha,L].
\]

Reversing the brackets in the table in the proof of
Lemma~\ref{lem:orth-q} implies
\[
 [Y_\alpha,X_{\varepsilon_a+\varepsilon_k}]=-Y_{\varepsilon_b-\varepsilon_k},
 \qquad
 [Y_\alpha,X_{\varepsilon_b+\varepsilon_k}]=Y_{\varepsilon_a-\varepsilon_k}.
\]
We also have $[Y_\alpha,Y_{\varepsilon_p+\varepsilon_k}]=0$ for $p=a,b$.
The PBW symmetrization $\beta:\Sym\g\to U$ is a $\g$-module
homomorphism for the adjoint actions. In degree $2$, this gives
\[
 [x,\beta(uv)]=\beta([x,u]v+u[x,v])
 \qquad(x,u,v\in\g).
\]
Taking $x=Y_\alpha$, we apply this formula to both summands of $L$
and use \eqref{eq:q-orth} to obtain
\begin{align*}
 [Y_\alpha,L]
 &=\beta\bigl(
 Y_{\varepsilon_a-\varepsilon_k}
 Y_{\varepsilon_b+\varepsilon_k}
 -
 Y_{\varepsilon_a+\varepsilon_k}
 Y_{\varepsilon_b-\varepsilon_k}
 \bigr)\\
 &=\beta(q_{abk}-h_{\varepsilon_k}Y_\alpha)\\
 &=R_{abk}-h_{\varepsilon_k}Y_\alpha.
\end{align*}
Here $\beta(h_{\varepsilon_k}Y_\alpha)=h_{\varepsilon_k}Y_\alpha$
because $k>b$ implies $[h_{\varepsilon_k},Y_\alpha]=0$.
Since $c(L)=L$, $c(Y_\alpha)=-X_\alpha$ and
$c(h_{\varepsilon_k})=-h_{\varepsilon_k}$, applying $c$
to the formula for $[Y_\alpha,L]$ gives
\[
 [X_\alpha,L]=-c(R_{abk})+h_{\varepsilon_k}X_\alpha.
\]
Consequently,
\begin{align*}
 [X_\alpha Y_\alpha,L]
 &=X_\alpha[Y_\alpha,L]+[X_\alpha,L]Y_\alpha\\
 &=X_\alpha R_{abk}-c(R_{abk})Y_\alpha
   +[h_{\varepsilon_k},X_\alpha]Y_\alpha\\
 &=X_\alpha R_{abk}-c(R_{abk})Y_\alpha,
\end{align*}
since $\alpha(h_{\varepsilon_k})=0$.

Summing over $a<b\le i<k\le j$ proves \eqref{eq:orth-comm}.
By Lemmas~\ref{lem:orth-q} and~\ref{lem:J-stability},
both $R_{abk}$ and $c(R_{abk})$ belong to $J\cap F_2U$.
Since $J$ is a two-sided ideal and $X_\alpha,Y_\alpha\in F_1U$,
each product on the right-hand side of \eqref{eq:orth-comm}
belongs to $J\cap F_3U$.
\end{proof}

Since each $\Sigma_k$ has weight zero, $q(\Sigma_k)$ commutes with
$q(\h)$. For $i<j$ with $a_i=a_j=2$, we deduce from
\eqref{eq:orthogonal-quadratic-Hamiltonian} and
Proposition~\ref{prop:orth-comm} that
\[
 [H_i^{(2)},H_j^{(2)}]=4[q(\Sigma_i),q(\Sigma_j)]=0.
\]
Since $H_i^{(1)}=q(h_{\omega_i})\in q(\h)$, all the Hamiltonians
in types $B$ and $D$ commute pairwise in $U/J$.

\section{Classical reconstruction from the quadratic Hamiltonians}
\label{sec:classical-reconstruction}
We return to the proof of Theorem~\ref{thm:quantum-integrable-systems}.
By Corollary~\ref{cor:low-degree-quantizations}, only types $E_7$ and $E_8$ remain.
In Sections~\ref{sec:classical-reconstruction}--\ref{sec:K-commutativity},
we work in these types and use Bourbaki's numbering of the simple roots.
The Cartan matrix is
$n=(n_{ij})=((\alpha_i,\alpha_j))$, so
$h_{\omega_i}=\sum_j(n^{-1})_{ij}h_j$.
We write $j\sim i$ when $n_{ij}=-1$.

We derive a formula for Tu's Hamiltonians $f_{d,i}$ using iterated
Poisson brackets with quadratic functions. This formula will be used
in Proposition~\ref{prop:quantum-lift-principal-symbol} to verify that
$q(\widetilde H_i^{(d)})$ lifts $f_{d,i}$ with respect to the PBW
filtration.

\subsection{The generating series \texorpdfstring{$A_i(z)$}{A(i,z)} and the functions \texorpdfstring{$k_{i,r}$}{k(i,r)}}
\label{subsec:classical-generating-series}
The degree bound in \eqref{eq:classical-hamiltonian-series} follows
from the $\mathfrak{sl}_2$-subalgebra associated with $\theta$.
The argument for this bound applies in every Lie type.
Since $\theta^\vee$ is dominant, every weight of $V_i$ has
$\theta^\vee$-value at most $a_i=\omega_i(\theta^\vee)$.
The restriction to
$\Span\{X_\theta,Y_\theta,\theta^\vee\}\simeq\mathfrak{sl}_2$
therefore has irreducible summands of highest weights at most $a_i$.
Hence $\pi_i(X_\theta)^{a_i+1}=0$.
By conjugation, $\pi_i(x)^{a_i+1}=0$ for $x\in\Om$.
The matrix entries of $\pi_i(x)^{a_i+1}$ are polynomial in $x$, so
they vanish on $\overline\Om$. Thus $f_{d,i}$ vanishes on
$\overline\Om$ for $d>a_i$, and $A_i(z)\in A[z^{-1}]$.
Since $A_i(z)$ has constant term $1$, it is invertible in $A[[z^{-1}]]$.

For $u\in z^{-1}A[[z^{-1}]]$, we define
\begin{equation}\label{eq:formal-log-exp}
 \log(1+u)=\sum_{m\ge1}\frac{(-1)^{m+1}}m u^m,\qquad
 \exp u=\sum_{m\ge0}\frac{u^m}{m!}.
\end{equation}
Since $u^m\in z^{-m}A[[z^{-1}]]$, each coefficient is a finite sum.

Let $Y_\hbar(\g)$ be the Drinfeld Yangian over $\C[\hbar]$ in the
current presentation, with generators
$x_{i,r}^\pm,h_{i,r}$ for $r\ge0$ as in \cite[Definition~2.1]{gnw}.
We use the PBW generators and grading of \cite[Section~A.4]{ftw}.
Here $\deg\hbar=1$ and a PBW generator of index $r$ has degree $r$,
so its $\hbar$-multiple has degree $r+1$.
As in \cite[Section~3D and Remark~3.6]{kwwy}, let $Y$ be the
$\C[\hbar]$-subalgebra of $Y_\hbar(\g)$ generated by the
$\hbar$-multiples of all these PBW generators, including those
corresponding to nonsimple roots.
By \cite[Lemma~A.1 and Theorem~A.7]{ftw}, $[Y,Y]\subseteq\hbar Y$
and the ordered monomials in these $\hbar$-multiples form a
$\C[\hbar]$-basis of $Y$.
Writing $\bar y=y+\hbar Y$ for $y\in Y$, we therefore have a
well-defined Poisson bracket on $Y/\hbar Y$ given by
\[
 \{\bar y,\overline{y'}\}=\overline{\hbar^{-1}[y,y']}.
\]
Among the PBW generators of $Y$ are the elements
\[
 E_i^{(s)}=\hbar x_{i,s-1}^+,\qquad
 F_i^{(s)}=\hbar x_{i,s-1}^-,\qquad
 h_i^{(s)}=\hbar h_{i,s-1}\qquad(s\ge1).
\]
We write $h_i^{(s)}$ for the element denoted by $H_i^{(s)}$
in \cite[Section~3D]{kwwy} and set
\[
 h_i(z)=1+\sum_{s\ge1}h_i^{(s)}z^{-s}.
\]
For the use of logarithms of Cartan generating series in the
Yangian, see \cite{lev} and \cite[Section~2.9]{gtl}.

Let $G$ be the simply connected complex algebraic group with Lie
algebra $\g$. Each $\pi_j$ integrates to a representation of $G$.
Write $G_1[[z^{-1}]]$ for the group of elements of $G(\C[[z^{-1}]])$
with constant term $1_G$.
We use the Poisson bracket on $G_1[[z^{-1}]]$ with the sign specified
in \cite[Proposition~5.2 and the discussion following it]{ktwwy}.
This is the sign compatible with the classical limit of $Y$ and is
opposite to the one in \cite[Proposition~2.13]{kwwy}.

With this sign convention, let
$\phi:Y/\hbar Y\xrightarrow{\sim}\C[G_1[[z^{-1}]]]$
be the graded Poisson isomorphism of \cite[Theorem~3.9]{kwwy},
where the grading on the coordinate ring is given by loop rotation
$g(z)\mapsto g(z/s)$ for $s\in\C^\times$.
For the PBW theorem used to prove that $\phi$ is surjective,
see \cite[Theorem~A.7]{ftw}.
We define the regular functions
\[
 \mathsf h_i^{(s)}=\phi(\overline{h_i^{(s)}}),\qquad
 \mathsf E_i^{(s)}=\phi(\overline{E_i^{(s)}})\quad(s\ge1),\qquad
 \mathsf F_i^{(1)}=\phi(\overline{F_i^{(1)}}).
\]
Applying $y\mapsto\phi(\bar y)$ to $h_i(z)$ coefficientwise, we have
$\mathsf h_i(z)=1+\sum_{s\ge1}\mathsf h_i^{(s)}z^{-s}$.
Define $\psi:\overline\Om\to G_1[[z^{-1}]]$ by $\psi(x)=\exp(-z^{-1}x)$.
We apply the pullback $\psi^*F=F\circ\psi$ coefficientwise to series,
fixing $z^{-1}$. For $g=\psi(x)$, the principal generalized
minor corresponding to $\omega_j$ in \cite[Section~2A and Theorem~3.9]{kwwy} is the matrix coefficient
\[
 \langle v^j,g(z)v_j\rangle
 =\langle v^j,e^{-z^{-1}\pi_j(x)}v_j\rangle
 =A_j(-z)(x).
\]
The last equality is \eqref{eq:classical-hamiltonian-series} with
$z$ replaced by $-z$. Since the exponent of this minor in
$\mathsf h_i(z)$ is $-n_{ji}=-n_{ij}$, we obtain
\begin{equation}\label{eq:classical-current-pullback}
 \psi^*\mathsf h_i(z)=\prod_j A_j(-z)^{-n_{ij}}
 \qquad\text{in } A[[z^{-1}]].
\end{equation}

To recover the coefficients of $\psi^*\mathsf h_i(z)$ by Poisson
brackets, we first derive a recursion in $Y$. Rescaling the Drinfeld
relations \cite[(2.3)--(2.4)]{gnw} and using $(\alpha_i,\alpha_i)=2$
yields
\[
 [E_i^{(s)},F_i^{(1)}]=\hbar h_i^{(s)},\qquad
 [h_i^{(1)},E_i^{(s)}]=2\hbar E_i^{(s)}
 \qquad(s\ge1).
\]
Taking $j=i$ and $r=0$ in \cite[(2.5)]{gnw}, replacing $s$ by
$s-1$ and multiplying by $\hbar^2$, we obtain
\[
 [h_i^{(2)},E_i^{(s)}]-[h_i^{(1)},E_i^{(s+1)}]
 =\hbar\bigl(h_i^{(1)}E_i^{(s)}+E_i^{(s)}h_i^{(1)}\bigr).
\]
Since $[h_i^{(1)},E_i^{(s)}]=2\hbar E_i^{(s)}$, the right-hand side
is $\tfrac12[(h_i^{(1)})^2,E_i^{(s)}]$. Hence
\[
 [h_i^{(2)}-\tfrac12(h_i^{(1)})^2,E_i^{(s)}]
 =2\hbar E_i^{(s+1)}.
\]
Dividing the commutators by $\hbar$, reducing modulo $\hbar Y$
and applying $\phi$, we obtain
\begin{equation}\label{eq:kwwy-h-bracket}
 \mathsf h_i^{(s)}=\{\mathsf E_i^{(s)},\mathsf F_i^{(1)}\}
 \qquad(s\ge1)
\end{equation}
and
\begin{equation}\label{eq:kwwy-E-bracket}
 \mathsf E_i^{(s+1)}
 =\tfrac12\left\{\mathsf h_i^{(2)}-\tfrac12(\mathsf h_i^{(1)})^2,
                   \mathsf E_i^{(s)}\right\}
 \qquad(s\ge1).
\end{equation}
By \eqref{eq:formal-log-exp}, we have
\[
 \mathsf h_i^{(2)}-\tfrac12(\mathsf h_i^{(1)})^2
 =[z^{-2}]\log\mathsf h_i(z).
\]
For the Poisson recursion on $\overline\Om$, we define
\[
 t_i:=[z^{-2}]\log(\psi^*\mathsf h_i(z)).
\]
Taking formal logarithms on both sides of
\eqref{eq:classical-current-pullback} and comparing the coefficients
of $z^{-2}$ using \eqref{eq:formal-log-exp} and
\eqref{eq:classical-hamiltonian-series}, we obtain
\begin{equation}\label{eq:classical-t}
 t_i=\psi^*\!\left(\mathsf h_i^{(2)}
       -\tfrac12(\mathsf h_i^{(1)})^2\right)
    =-\tfrac12\sum_j n_{ij}(f_{2,j}-f_{1,j}^2).
\end{equation}
We now define the following functions on $\overline\Om$ by recursion.
\begin{equation}\label{eq:classical-root-recursion}
 x_{i,0}=\kappa(E_{i,0}),\qquad
 x_{i,r+1}=\frac12\{t_i,x_{i,r}\},\qquad
 k_{i,r}=\{x_{i,r},\kappa(F_{i,0})\},\qquad r\ge0.
\end{equation}
Since $\{A_p,A_q\}\subseteq A_{p+q-1}$,
$t_i\in A_2$, and $\kappa(E_{i,0}),\kappa(F_{i,0})\in A_1$,
induction gives $x_{i,r},k_{i,r}\in A_{r+1}$ for all $r\ge0$.

\begin{lemma}\label{lem:classical-reconstruction}
For every node $i$, one has
\begin{equation}\label{eq:classical-cartan-series}
 1+\sum_{r\ge0}k_{i,r}z^{-(r+1)}
 =\frac{\prod_{j\sim i}A_j(-z)}{A_i(-z)^2}
 =\prod_j A_j(-z)^{-n_{ij}}
 \qquad\text{in }A[[z^{-1}]].
\end{equation}
Moreover, $k_{i,r}\ne0$ and $x_{i,r}\ne0$ in $A$ for every $r\ge0$.
\end{lemma}

We prove Lemma~\ref{lem:classical-reconstruction} at the end
of the next subsection.

\subsection{The Cartan series and the Poisson recursion}
We first show that $\psi^*$ preserves Poisson brackets.
We then use \eqref{eq:classical-root-recursion} to identify
$\psi^*\mathsf E_i^{(r+1)}$ with $x_{i,r}$ and
$\psi^*\mathsf h_i^{(r+1)}$ with $k_{i,r}$.

\begin{lemma}\label{lem:classical-poisson-map}
The pullback $\psi^*:\C[G_1[[z^{-1}]]]\to A$ is a surjective Poisson
algebra homomorphism for the bracket of \cite[Proposition~5.2]{ktwwy}
on $\C[G_1[[z^{-1}]]]$ and the KKS bracket \eqref{eq:kks} on $A$.
\end{lemma}
\begin{proof}
By \cite[Lemma~2.9]{tu}, $x\mapsto\exp(z^{-1}x)$ identifies
$\overline\Om$ with the reduced affine Grassmannian slice
$\overline{\mathcal W}^{\theta^\vee}_0$ as varieties.
Since $x\mapsto -x$ is an automorphism of $\overline\Om$,
the map
\[
 \psi:\overline\Om\xrightarrow{\sim}
 \overline{\mathcal W}^{\theta^\vee}_0,\qquad
 x\longmapsto\exp(-z^{-1}x),
\]
is also an isomorphism of varieties.
By \cite[Theorem~2.5 and Section~2G]{kwwy}, this slice is the
reduced closure of a symplectic leaf in $G_1[[z^{-1}]]$.
Changing the overall sign of
the bracket preserves the symplectic leaves, so the slice is a closed
Poisson subvariety for our choice of sign. The map $\psi^*$ factors as
restriction followed by an algebra isomorphism
\[
 \C[G_1[[z^{-1}]]]\twoheadrightarrow
 \C[\overline{\mathcal W}^{\theta^\vee}_0]\xrightarrow{\sim} A.
\]
Since the linear functions $\kappa(a)$, $a\in\g$, generate $A$,
it suffices to compare the two Poisson brackets on these generators.
For this purpose, we construct functions $p_a$ on $G_1[[z^{-1}]]$
satisfying
\[
 \psi^*p_a=\kappa(a),\qquad
 \{p_a,p_b\}=p_{[a,b]}.
\]
Identify $\g$ with the Lie subalgebra of $Y_\hbar(\g)$ generated by
$x_{i,0}^\pm,h_{i,0}$ as in \cite[Section~A.4 and Theorem~B.3]{ftw}.
The PBW generators of $Y$ of degree one are $\hbar$ times a basis
of $\g$ by \cite[Theorem~A.7]{ftw}. For $a\in\g$ we may therefore set
$p_a=\phi(\overline{\hbar a})$.
In the notation of \cite[Section~2A]{kwwy}, we take $e_i=E_{i,0}$
and $f_i=F_{i,0}$. In types $E_7$ and $E_8$, the corresponding
standard Chevalley generators are $e_i'=-E_{i,0}$, $f_i'=-F_{i,0}$
and $h_i'=h_i$. With this choice,
\[
 \mathsf E_i^{(1)}=p_{E_{i,0}},\qquad
 \mathsf F_i^{(1)}=p_{F_{i,0}},\qquad
 \mathsf h_i^{(1)}=p_{h_i}.
\]
For $a,b\in\g$, the definition of the bracket gives
\[
 \{p_a,p_b\}
 =\phi\bigl(\{\overline{\hbar a},\overline{\hbar b}\}\bigr)
 =\phi\!\left(\overline{\frac{[\hbar a,\hbar b]}{\hbar}}\right)
 =\phi\bigl(\overline{\hbar[a,b]}\bigr)=p_{[a,b]}.
\]

To compute $\psi^*p_a$, recall that $\phi$ is induced by the pairing
in \cite[Corollary~3.4 and the paragraph preceding Theorem~3.9]{kwwy}.
Evaluating this pairing on $z^{-1}y$ and $a$ as in
\cite[Section~2F, p.~869]{kwwy}, we obtain
\[
 (dp_a)_{1_G}(z^{-1}y)=\langle z^{-1}y,a\rangle=-\kappa(y,a)
 \qquad(y\in\g).
\]
Since $\phi$ is graded and $\overline{\hbar a}$ has degree one,
$p_a(g(z/s))=s\,p_a(g(z))$ for $s\in\C^\times$.
For $g=\psi(x)$ this reads $p_a(\psi(sx))=s\,p_a(\psi(x))$,
also at $s=0$ by regularity. Differentiating at $s=0$ yields
\begin{equation}\label{eq:pullback-linear-functions}
 (\psi^*p_a)(x)
 =\left.\frac{d}{ds}\right|_{s=0}p_a(\psi(sx))
 =(dp_a)_{1_G}(-z^{-1}x)=\kappa(x,a).
\end{equation}
Since the $\kappa(a)$ generate $A$, the restrictions of the $p_a$
generate $\C[\overline{\mathcal W}^{\theta^\vee}_0]$.
On these generators, \eqref{eq:pullback-linear-functions} and
\eqref{eq:kks} give
\[
 \psi^*\{p_a,p_b\}=\psi^*p_{[a,b]}=\kappa([a,b])
 =\{\psi^*p_a,\psi^*p_b\}.
\]
The Leibniz rule extends the equality to all functions on the slice.
Since restriction to the slice is Poisson, so is $\psi^*$.
\end{proof}

\begin{proof}[Proof of Lemma~\ref{lem:classical-reconstruction}]
By \eqref{eq:classical-current-pullback}, to prove
\eqref{eq:classical-cartan-series} it suffices to show that
$\psi^*\mathsf h_i^{(r+1)}=k_{i,r}$ for every $r\ge0$.

Taking $a=E_{i,0},F_{i,0},h_i$ in
\eqref{eq:pullback-linear-functions} gives
\[
 \psi^*\mathsf E_i^{(1)}=\kappa(E_{i,0}),\qquad
 \psi^*\mathsf F_i^{(1)}=\kappa(F_{i,0}),\qquad
 \psi^*\mathsf h_i^{(1)}=\kappa(h_i).
\]
Applying the Poisson homomorphism $\psi^*$ of
Lemma~\ref{lem:classical-poisson-map} to \eqref{eq:kwwy-E-bracket}
and using \eqref{eq:classical-t}, we obtain
\[
 \psi^*\mathsf E_i^{(s+1)}
 =\tfrac12\{t_i,\psi^*\mathsf E_i^{(s)}\}
 \qquad(s\ge1).
\]
Since $\psi^*\mathsf E_i^{(1)}=\kappa(E_{i,0})=x_{i,0}$,
\eqref{eq:classical-root-recursion} gives
$\psi^*\mathsf E_i^{(s)}=x_{i,s-1}$ for all $s\ge1$ by induction.

Finally, applying $\psi^*$ to \eqref{eq:kwwy-h-bracket} with $s=r+1$,
we obtain
\[
 \psi^*\mathsf h_i^{(r+1)}
 =\{\psi^*\mathsf E_i^{(r+1)},\psi^*\mathsf F_i^{(1)}\}
 =\{x_{i,r},\kappa(F_{i,0})\}=k_{i,r}\qquad(r\ge0).
\]
Replacing $\psi^*\mathsf h_i^{(r+1)}$ by $k_{i,r}$ in
\eqref{eq:classical-current-pullback} yields \eqref{eq:classical-cartan-series}.

It remains to prove that $k_{i,r}\ne0$ for every $r\ge0$,
since $k_{i,r}=\{x_{i,r},\kappa(F_{i,0})\}$ then implies
$x_{i,r}\ne0$.
By \eqref{eq:classical-hamiltonian-series}, $A_i(-z)$ is invertible in
$\C[f_{1,i},\ldots,f_{a_i,i}][[z^{-1}]]$.
It follows from \eqref{eq:classical-cartan-series} that
each $k_{i,r}$ is a polynomial in the selected Hamiltonians.
By \cite[Theorem~1.1(2)]{tu}, the functions $f_{d,i}$ with
$1\le i\le\ell$ and $1\le d\le a_i$ are algebraically independent.
For each node $i$, the subalgebra they generate therefore admits a
specialization sending $f_{1,i}$ to $1$ and all other selected
Hamiltonians to $0$. The right-hand side of
\eqref{eq:classical-cartan-series} becomes
\[
 (1-z^{-1})^{-2}=1+\sum_{r\ge0}(r+2)z^{-(r+1)}.
\]
Thus $k_{i,r}$ specializes to $r+2\ne0$.
\end{proof}

\subsection{Expression of the Hamiltonians in terms of \texorpdfstring{$k_{i,r}$}{k(i,r)}}
To recover each $A_i(-z)$ from the products in
\eqref{eq:classical-cartan-series}, we take formal logarithms.
The series $A_m(-z)$ commute and have constant term $1$, so
\[
 \log\!\left(1+\sum_{r\ge0}k_{j,r}z^{-(r+1)}\right)
 =\log\!\left(\prod_m A_m(-z)^{-n_{jm}}\right)
 =-\sum_m n_{jm}\log A_m(-z).
\]
This linear system for the series $\log A_m(-z)$ has coefficient
matrix $-n$.
Multiplying the $j$th equation by $-(n^{-1})_{ij}$ and summing over $j$
gives $\log A_i(-z)$ on the right. Taking formal exponentials yields
\begin{equation}\label{eq:classical-reconstruction}
 \exp\!\left(-\sum_j(n^{-1})_{ij}
       \log\!\left(1+\sum_{r\ge0}k_{j,r}z^{-(r+1)}\right)\right)
 =A_i(-z).
\end{equation}
By \eqref{eq:classical-hamiltonian-series}, $f_{d,i}=(-1)^dd![z^{-d}]A_i(-z)$.
Only coefficients with $r<d$ contribute to order $z^{-d}$ in
\eqref{eq:classical-reconstruction}. Consequently
\[
 f_{d,i}\in\C[k_{j,r}:1\le j\le\ell,\ 0\le r<d].
\]
For example, node $7$ of $E_7$ has only one neighbor, node $6$,
and $a_7=1$, $a_6=2$. Thus \eqref{eq:classical-cartan-series} gives
\[
 1+\sum_{r\ge0}k_{7,r}z^{-(r+1)}=
 \frac{1-f_{1,6}z^{-1}+\tfrac12 f_{2,6}z^{-2}}
 {(1-f_{1,7}z^{-1})^2}.
\]
Taking the coefficient of $z^{-3}$ on both sides gives
\begin{equation}\label{eq:classical-r2-example}
 k_{7,2}=4f_{1,7}^3-3f_{1,7}^2f_{1,6}+f_{1,7}f_{2,6}.
\end{equation}
By Lemma~\ref{lem:classical-reconstruction}, $k_{7,2}$ is nonzero
even though only the linear Hamiltonian is selected at node $7$.

\section{Quantum reconstruction and the selected Hamiltonians}
\label{sec:quantum-reconstruction}
We replace the Poisson brackets in \eqref{eq:classical-root-recursion}
by commutators in $U$ and use \eqref{eq:classical-reconstruction}
to construct lifts in all selected degrees.
We then show that in degrees at most $3$, we may use
PBW symmetrizations while preserving commutativity in $\A$.

\subsection{Quadratic elements and recursive construction}
\label{subsec:quadratic-recursion}
\revision{To lift $t_i$ in \eqref{eq:classical-t}, we replace each difference
$f_{2,j}-f_{1,j}^2$ by $\beta(P_j^{(2)})-h_{\omega_j}^2$ and
keep the coefficients $-\tfrac12 n_{ij}$.}
For each $\alpha\in\Delta^+$, write $\alpha=\sum_j n_j(\alpha)\alpha_j$.
For each node $i$, we define
\begin{equation}\label{eq:quadratic-elements}
 \begin{aligned}
 Q_i&=\beta(P_i^{(2)}),\\
 S_i&=Q_i-h_{\omega_i}^2
     =\sum_{\alpha\in\Delta^+}n_i(\alpha)\beta(X_\alpha Y_\alpha),\\
 T_i&=-\frac12\sum_j n_{ij}S_j
     =-\frac12\sum_{\alpha\in\Delta^+}
         (\alpha_i,\alpha)\beta(X_\alpha Y_\alpha).
 \end{aligned}
\end{equation}
The expression for $S_i$ follows from Proposition~\ref{prop:general-quadratic},
and the expression for $T_i$ uses
$(\alpha_i,\alpha)=\sum_j n_{ij}n_j(\alpha)$.
By \eqref{eq:pbw-classical-limit}, we have
\[
 q(Q_i)+F_1\A=f_{2,i}.
\]
For $a_i\ge2$, the function $f_{2,i}$ belongs to the
Poisson-commuting family in \cite[Theorem~1.1(2)]{tu}.
Since $a_7=1$ in type $E_7$, the identity
$\pi_i(x)^{a_i+1}=0$ proved in
Section~\ref{subsec:classical-generating-series} implies that
$f_{2,7}$ vanishes on $\overline\Om$.
Thus the functions $f_{2,i}$ Poisson commute for all $i$.
Each $Q_i$ has weight zero by \eqref{eq:quadratic-elements},
and Lemma~\ref{lem:H-involutions} gives $\tau(Q_i)=c(Q_i)=Q_i$.
Proposition~\ref{prop:low-degree-commutativity}
with $d=e=2$ implies $[q(Q_i),q(Q_j)]=0$ for all $i,j$.
Since each $Q_i$ commutes with $\h$, it follows from
\eqref{eq:quadratic-elements} that
\begin{equation}\label{eq:Tcomm}
 [q(T_i),q(T_j)]=0\quad\text{in }\A,\qquad
 [T_i,h]=0\quad\text{in }U\quad(h\in\h).
\end{equation}
\begin{definition}[Recursive elements]\label{def:root-coefficients}
With $E_{i,0}=X_{\alpha_i}$ and $F_{i,0}=Y_{\alpha_i}$
as in Section~\ref{sec:setup}, we define $E_{i,r},F_{i,r},K_{i,r}\in U$ by
\begin{equation}\label{eq:quantum-root-recursion}
 E_{i,r}=2^{-r}(\ad T_i)^rE_{i,0},\qquad
 F_{i,r}=(-2)^{-r}(\ad T_i)^rF_{i,0},\qquad
 K_{i,r}=[E_{i,r},F_{i,0}]\quad(r\ge0).
\end{equation}
\end{definition}
Since $T_i\in F_2U$ and
$[F_pU,F_qU]\subseteq F_{p+q-1}U$, induction on $r$ gives
$E_{i,r},F_{i,r},K_{i,r}\in F_{r+1}U$.
Since $f_{1,i}=\kappa(h_{\omega_i})$, we have
$q(h_{\omega_i}^2)+F_1\A=f_{1,i}^2$ under $\gr_2\A\simeq A_2$.
The images of $q(E_{i,0})$ and $q(F_{i,0})$ in
$\gr_1\A$ are $\kappa(E_{i,0})$ and
$\kappa(F_{i,0})$, respectively.
For every $r\ge0$, we have
\begin{equation}\label{eq:classical-symbols}
 q(T_i)+F_1\A=t_i,\qquad
 q(E_{i,r})+F_r\A=x_{i,r},\qquad
 q(K_{i,r})+F_r\A=k_{i,r}.
\end{equation}
The first equality follows from the definitions of $S_i$ and $T_i$ and
\eqref{eq:classical-t}. By \eqref{eq:induced-poisson-bracket}, the
commutator $E_{i,r+1}=\tfrac12[T_i,E_{i,r}]$ induces the Poisson recursion
for $x_{i,r+1}$ in \eqref{eq:classical-root-recursion}. Starting from
$x_{i,0}=\kappa(E_{i,0})$, we obtain the second equality by induction on $r$.
Applying \eqref{eq:induced-poisson-bracket} to $K_{i,r}=[E_{i,r},F_{i,0}]$
gives the third.
By Lemma~\ref{lem:classical-reconstruction}, both $x_{i,r}$ and
$k_{i,r}$ are nonzero. Hence \eqref{eq:classical-symbols} shows that
$q(E_{i,r})$ and $q(K_{i,r})$ have filtration degree exactly $r+1$
for every $r\ge0$. In type $E_7$, for example, $q(K_{7,2})$ has
classical limit \eqref{eq:classical-r2-example}.

\subsection{Definition of \texorpdfstring{$\widetilde H_i^{(d)}$}{the quantum lifts} and classical limits in \texorpdfstring{$\gr\A$}{the associated graded algebra}}
\revision{We replace the $k_{j,r}$ in \eqref{eq:classical-reconstruction}
by the coefficients $K_{j,r}$ of \eqref{eq:K-series}.
In $U$ we do not assume that coefficients at different nodes commute.
A product of powers of the $K_j(z)$ would require us to order the
factors, and $\tau$ would reverse that order. We therefore keep the exponential
of a sum of logarithms, using \eqref{eq:formal-log-exp} in $U[[z^{-1}]]$.
Once the $q(K_{j,r})$ are known to commute, we can write the result
in $\A$ as a product (Remark~\ref{rem:quantum-product-expression}).}

\begin{definition}[Quantum lift]\label{def:quantum-lift}
For $1\le d\le a_i$, we define $\widetilde H_i^{(d)}\in U$ by
\begin{equation}\label{eq:quantum-lift}
 \widetilde H_i^{(d)}=(-1)^dd!\,[z^{-d}]
 \exp\!\left(-\sum_j(n^{-1})_{ij}\log K_j(z)\right).
\end{equation}
\end{definition}
The sum over $j$ in
\eqref{eq:quantum-lift} can involve coefficients $K_{j,r}$ with
$r+1>a_j$ even when $d\le a_i$.

The Chevalley relation gives $K_{i,0}=[E_{i,0},F_{i,0}]=h_i$.
Setting $j=i$ in \eqref{eq:initial-EF-commutators} of
Lemma~\ref{lem:initial-root} gives
\[
 K_{i,1}=[E_{i,1},F_{i,0}]=T_i+\tfrac12 h_i^2.
\]
\revision{The analogue of \eqref{eq:classical-t} in $U$ is therefore
\[
 [z^{-2}]\log K_i(z)=K_{i,1}-\tfrac12 K_{i,0}^2=T_i.
\]
Using $T_j=-\tfrac12\sum_m n_{jm}S_m$, we obtain}
\[
 -\sum_j(n^{-1})_{ij}\log K_j(z)
 \equiv-h_{\omega_i}z^{-1}+\frac12S_iz^{-2}\pmod{z^{-3}}.
\]
Expanding the exponential in \eqref{eq:quantum-lift} through order $z^{-2}$ gives
\begin{equation}\label{eq:first-lifts}
 \begin{aligned}
 \widetilde H_i^{(1)}&=h_{\omega_i} &&\text{for every node }i,\\
 \widetilde H_i^{(2)}&=h_{\omega_i}^2+S_i=Q_i &&\text{for }a_i\ge2.
 \end{aligned}
\end{equation}

\begin{proposition}\label{prop:quantum-lift-principal-symbol}
For $1\le d\le a_i$, we have
\begin{equation*}
 \gr\!\left(q(\widetilde H_i^{(d)})\right)=f_{d,i}\qquad\text{under }\gr\A\simeq A.
\end{equation*}
\end{proposition}

\begin{proof}
The series $K_j(z)-1$ and $\log K_j(z)$ have zero constant term.
Thus only powers up to $d$ in each expansion in \eqref{eq:quantum-lift}
contribute to the coefficient of $z^{-d}$.
It follows that $\widetilde H_i^{(d)}$ is a finite linear combination of
ordered monomials
\[
 K_{j_1,r_1}\cdots K_{j_m,r_m},
 \qquad \sum_{\nu=1}^m(r_\nu+1)=d.
\]
Each lies in $(F_dU)_0$. By \eqref{eq:classical-symbols} and
multiplication in $\gr\A$, its image in $\gr_d\A$ is
$k_{j_1,r_1}\cdots k_{j_m,r_m}$. By \eqref{eq:classical-reconstruction}
and \eqref{eq:classical-hamiltonian-series}, we obtain
\[
 q(\widetilde H_i^{(d)})+F_{d-1}\A
 =(-1)^dd!\,[z^{-d}]A_i(-z)=f_{d,i}.
\]
Since $f_{d,i}\ne0$ for $1\le d\le a_i$ by \cite[Theorem~1.1(2)]{tu},
it is the classical limit of $q(\widetilde H_i^{(d)})$.
\end{proof}

\subsection{Commutativity in $U/J$}
To prove that the elements $q(\widetilde H_i^{(d)})$ commute
pairwise, we use the following theorem. We prove it in
Section~\ref{sec:K-commutativity}.

\begin{theorem}\label{thm:K-commutativity}
For all nodes $i,j$ and $r,s\ge0$,
\[
 [q(K_{i,r}),q(K_{j,s})]=0\qquad\text{in }\A.
\]
Equivalently, $[K_{i,r},K_{j,s}]\in J$ in $U$.
\end{theorem}
\begin{corollary}
\label{cor:quantum-lift-commutativity}
The elements $q(\widetilde H_i^{(d)})$, $1\le d\le a_i$, commute
pairwise and with $q(\h)$.
\end{corollary}
\begin{proof}
By the proof of Proposition~\ref{prop:quantum-lift-principal-symbol},
each $q(\widetilde H_i^{(d)})$ is a polynomial in the $q(K_{j,r})$
with $r\le d-1$. The elements $q(K_{j,r})$ commute pairwise by
Theorem~\ref{thm:K-commutativity} and commute with $q(\h)$
because they have weight zero.
\end{proof}

\begin{remark}\label{rem:quantum-product-expression}
By Theorem~\ref{thm:K-commutativity}, the coefficients of the
series $q(K_j(z))$ commute pairwise. Thus in $\A[[z^{-1}]]$,
\[
 \exp\!\left(-\sum_j(n^{-1})_{ij}\log q(K_j(z))\right)
 =\prod_j q(K_j(z))^{-(n^{-1})_{ij}},
\]
where $q(K_j(z))^t:=\exp(t\log q(K_j(z)))$ for $t\in\C$.
Taking the coefficient of $z^{-d}$ on both sides and multiplying by
$(-1)^d d!$, we recover \eqref{eq:intro-construction} by the definition
of $\widetilde H_i^{(d)}$ in \eqref{eq:quantum-lift}.
\end{remark}

\subsection{Comparison with PBW symmetrization}
\label{subsec:low-degree-symmetrization}
By \eqref{eq:first-lifts}, $\widetilde H_i^{(d)}=\beta(P_i^{(d)})$
for $1\le d\le\min(2,a_i)$.
To replace $q(\widetilde H_i^{(3)})$ by $q(\beta(P_i^{(3)}))$
without affecting commutativity, it suffices to show that
their difference lies in $q(\h)$ for every $i$ with $a_i\ge3$.
Indeed, $q(\h)$ is abelian and commutes with all
$q(\widetilde H_j^{(d)})$ by Corollary~\ref{cor:quantum-lift-commutativity}.

\begin{proposition}\label{prop:cubic-difference-in-Cartan}
\revision{Fix a node $i$. For $2\le d\le a_i$, we have
\[
 u_d:=q(\widetilde H_i^{(d)})-q(\beta(P_i^{(d)}))
 \in (F_{d-2}\A)_0.
\]
If $a_i\ge3$, then $u_3\in q(\h)$.}
\end{proposition}
\begin{proof}
By Proposition~\ref{prop:quantum-lift-principal-symbol} and
\revision{\eqref{eq:pbw-classical-limit}, both lifts have classical limit
$f_{d,i}$. Since each has weight zero, their difference $u_d$
lies in $(F_{d-1}\A)_0$.

As in the proof of Proposition~\ref{prop:low-degree-commutativity},
we use $\tau$ to lower the filtration bound by one.
By Lemma~\ref{lem:involutions-pbw}, $\tau$ acts by $(-1)^{d-1}$
on $\gr_{d-1}\A$. It therefore suffices to prove that
$\tau(u_d)=(-1)^du_d$. By Lemma~\ref{lem:H-involutions}, we have
$\tau(\beta(P_i^{(d)}))=(-1)^d\beta(P_i^{(d)})$.
It remains to show that
$\tau(\widetilde H_i^{(d)})=(-1)^d\widetilde H_i^{(d)}$.}

In $U$, we have $\tau(T_j)=T_j$ and $\tau(E_{j,0})=-E_{j,0}$.
Since $\tau(E_{j,r+1})=-\tfrac12[T_j,\tau(E_{j,r})]$, induction gives
$\tau(E_{j,r})=(-1)^{r+1}E_{j,r}$. Using $\tau(F_{j,0})=-F_{j,0}$,
we obtain
\[
 \tau(K_{j,r})=-[\tau(E_{j,r}),\tau(F_{j,0})]=(-1)^{r+1}K_{j,r}.
\]
Applying $\tau$ coefficientwise gives $\tau(K_j(z))=K_j(-z)$.

\revision{Since $\tau(B^m)=\tau(B)^m$ for $B\in U[[z^{-1}]]$ and $m\ge0$,
$\tau$ commutes with the formal logarithm and exponential.
Comparing coefficients in \eqref{eq:quantum-lift} gives
$\tau(\widetilde H_i^{(d)})=(-1)^d\widetilde H_i^{(d)}$.
Passing to $\A$ gives $\tau(u_d)=(-1)^du_d$. It follows that
\[
 2(-1)^du_d=\tau(u_d)-(-1)^{d-1}u_d\in F_{d-2}\A.
\]

In particular, $u_3\in(F_1\A)_0$ when $a_i\ge3$.
Since $J\cap F_1U=\{0\}$ by Section~\ref{sec:setup}, $q$ identifies
$F_1U=\C 1\oplus\g$ with $F_1\A$ as $\h$-modules. Thus
$(F_1\A)_0=\C 1_\A\oplus q(\h)$. The identity $\tau(u_3)=-u_3$
forces the scalar component to vanish, since $\tau$ fixes scalars
and negates $q(\h)$. Hence $u_3\in q(\h)$.}
\end{proof}

For $a_i\ge4$, the bound $u_4\in(F_2\A)_0$ alone does not imply
$u_4\in q(\h)$. For $4\le d\le a_i$, we therefore take
$H_i^{(d)}=q(\widetilde H_i^{(d)})$.

\Needspace{6\baselineskip}
\begin{proof}[Proof of Theorem~\ref{thm:quantum-integrable-systems} in types $E_7$ and $E_8$]
Assume Theorem~\ref{thm:K-commutativity}. By
Corollary~\ref{cor:quantum-lift-commutativity}, the elements
$q(\widetilde H_i^{(d)})$ commute pairwise and with $q(\h)$.
By \eqref{eq:first-lifts}, they coincide with $H_i^{(d)}$ in
degrees one and two, and they do so by definition for $d\ge4$.
In degree three, Proposition~\ref{prop:cubic-difference-in-Cartan}
gives
\[
 q(\widetilde H_i^{(3)})-H_i^{(3)}\in q(\h)\qquad(a_i\ge3).
\]
Since $q(\h)$ is abelian, the $H_i^{(d)}$ still commute pairwise
and have weight zero.

The equality $\gr H_i^{(d)}=f_{d,i}$ follows from
\eqref{eq:pbw-classical-limit} for $d\le3$ and
Proposition~\ref{prop:quantum-lift-principal-symbol} for $d\ge4$.
By \cite[Theorem~1.1(2)]{tu}, the $f_{d,i}$ form a complete
integrable system on $\Om$. Hence the $H_i^{(d)}$ form a complete
quantum integrable system in $\A$, with $17$ Hamiltonians
in type $E_7$ and $29$ in type $E_8$.
\end{proof}

\subsection{The highest-degree Hamiltonians in types \texorpdfstring{$E_7$ and $E_8$}{E7 and E8}}
We illustrate \eqref{eq:quantum-lift} at node $4$, where $a_4=4$
in type $E_7$ and $a_4=6$ in type $E_8$.
For each node $i$ and $d\ge1$, the logarithmic expansion gives
\begin{equation}\label{eq:Lcoeff}
 L_{i,d}=[z^{-d}]\log K_i(z)
 =\sum_{m=1}^d\frac{(-1)^{m+1}}m
   \sum_{\substack{p_1+\cdots+p_m=d\\p_1,\ldots,p_m\ge1}}
   K_{i,p_1-1}\cdots K_{i,p_m-1}.
\end{equation}
Each coefficient is a finite sum of products in $U$, with the factors
in the displayed order. In particular,
\[
 L_{i,1}=h_i,\qquad L_{i,2}=T_i,\qquad
 L_{i,3}=K_{i,2}-h_iT_i-\tfrac16h_i^3.
\]

We now work in $\A$, writing $L_{j,d}$ for $q(L_{j,d})$.
By Theorem~\ref{thm:K-commutativity} these coefficients commute.
In type $E_7$, the fourth row of $n^{-1}$ is $(4,6,8,12,9,6,3)$.
Since $H_4^{(4)}=q(\widetilde H_4^{(4)})$ by
Theorem~\ref{thm:quantum-integrable-systems}, expanding
\eqref{eq:quantum-lift} gives
\begin{equation*}
 \begin{aligned}
 H_4^{(4)}={}&h_{\omega_4}^4+6h_{\omega_4}^2S_4+3S_4^2\\
 &+24h_{\omega_4}\sum_j(n^{-1})_{4j}L_{j,3}
       -24\sum_j(n^{-1})_{4j}L_{j,4}.
 \end{aligned}
\end{equation*}
In type $E_8$, the fourth row of $n^{-1}$ is $(10,15,20,30,24,18,12,6)$.
The same expansion through degree six gives
\begin{equation*}
 \begin{aligned}
 H_4^{(6)}={}&h_{\omega_4}^6+15h_{\omega_4}^4S_4
          +45h_{\omega_4}^2S_4^2+15S_4^3\\
 &+120(h_{\omega_4}^3+3h_{\omega_4}S_4)
             \sum_j(n^{-1})_{4j}L_{j,3}
       +360\left(\sum_j(n^{-1})_{4j}L_{j,3}\right)^2\\
 &-360(h_{\omega_4}^2+S_4)\sum_j(n^{-1})_{4j}L_{j,4}
       +720h_{\omega_4}\sum_j(n^{-1})_{4j}L_{j,5}
       -720\sum_j(n^{-1})_{4j}L_{j,6}.
 \end{aligned}
\end{equation*}
By \eqref{eq:Lcoeff}, the quartic and sextic Hamiltonians require only
the iterated commutators $K_{j,r}$ of \eqref{eq:quantum-root-recursion}
with $0\le r\le3$ and $0\le r\le5$, respectively.

\section{The Yangian homomorphism and commutativity in \texorpdfstring{$U/J$}{U/J}}
\label{sec:K-commutativity}
Following \cite[paragraph preceding (2.9)]{gnw}, we write
$Y(\g)$ for the Yangian at $\hbar=1$.
By \cite[Section~3D, Remark~3.6]{kwwy} and \cite[Section~A.3, (A.8)]{ftw},
the inclusion $Y\subseteq Y_\hbar(\g)$ induces an isomorphism
\[
 Y/(\hbar-1)Y\xrightarrow{\sim}Y(\g).
\]
Under this isomorphism, the images of
$E_i^{(r+1)},F_i^{(r+1)},h_i^{(r+1)}$ are
$x_{i,r}^+,x_{i,r}^-,h_{i,r}$, respectively.
To prove Theorem~\ref{thm:K-commutativity}, we construct a homomorphism
$\rho_0:Y(\g)\to U/J$ sending the commuting Cartan generators $h_{i,r}$
to $q(K_{i,r})$.

\Needspace{14\baselineskip}
\subsection{Commutators in \texorpdfstring{$U$}{U}}
\begin{lemma}\label{lem:initial-root}
For $\g$ of type $E_7$ or $E_8$ and all nodes $a,i,j$, the following
identities hold in $U$ with the normalization fixed in Section~\ref{sec:setup}.
\begin{align}
 [T_a,E_{i,0}]&=n_{ai}E_{i,1},\qquad
 [T_a,F_{i,0}]=-n_{ai}F_{i,1},\label{eq:initial-action}\\
 [E_{i,1},F_{j,0}]&=[E_{i,0},F_{j,1}]
      =\delta_{ij}(T_i+\tfrac12h_i^2),
      \label{eq:initial-EF-commutators}\\
 [E_{i,1},E_{j,0}]-[E_{i,0},E_{j,1}]
 &=\tfrac{n_{ij}}2(E_{i,0}E_{j,0}+E_{j,0}E_{i,0}),
       \label{eq:initial-EE-commutators}\\
 [F_{i,1},F_{j,0}]-[F_{i,0},F_{j,1}]
 &=-\tfrac{n_{ij}}2(F_{i,0}F_{j,0}+F_{j,0}F_{i,0}).
       \label{eq:initial-FF-commutators}
\end{align}
\end{lemma}
\begin{proof}
In the formulas of \cite[Theorem~2.6]{grw},
we use the form $\kappa$ and take $x_\alpha^+=X_\alpha$ and
$x_\alpha^-=Y_\alpha$. By Section~\ref{sec:setup}, these vectors
satisfy $\kappa(X_\alpha,Y_\alpha)=1$ and agree with $E_{i,0},F_{i,0}$ at
$\alpha=\alpha_i$. In types $E_7$ and $E_8$, the form induced by $\kappa$ on
$\h^*$ yields $(\alpha_a,\alpha_i)=n_{ai}$.
Let $\mathsf v_i,\mathsf w_i^\pm\in F_2U$ be the quadratic corrections
in Drinfeld's change of generators with these choices. In particular,
\[
 \mathsf v_i=\frac14\sum_{\alpha\in\Delta^+}
 (\alpha_i,\alpha)
 (X_\alpha Y_\alpha+Y_\alpha X_\alpha)-\frac12h_i^2.
\]
Using $X_\alpha Y_\alpha+Y_\alpha X_\alpha=2\beta(X_\alpha Y_\alpha)$
and the formula for $T_i$ in \eqref{eq:quadratic-elements}, we obtain
\begin{equation}\label{eq:quadratic-normalization}
 \mathsf v_i=-T_i-\tfrac12h_i^2,\qquad
 \widetilde{\mathsf v}_i
 :=\mathsf v_i+\tfrac12h_i^2=-T_i.
\end{equation}

By \cite[Lemma~2.7, (2.17)]{grw}, we have
\[
 [\widetilde{\mathsf v}_a,E_{i,0}]=n_{ai}\mathsf w_i^+,
 \qquad
 [\widetilde{\mathsf v}_a,F_{i,0}]=-n_{ai}\mathsf w_i^-.
\]
Taking $a=i$ and using \eqref{eq:quantum-root-recursion}, we obtain
\[
 \mathsf w_i^+=-\tfrac12[T_i,E_{i,0}]=-E_{i,1},\qquad
 \mathsf w_i^-=\tfrac12[T_i,F_{i,0}]=-F_{i,1}.
\]
Substituting $\widetilde{\mathsf v}_a=-T_a$ from
\eqref{eq:quadratic-normalization} and the above formulas for
$\mathsf w_i^\pm$ into \cite[(2.17)]{grw}, we obtain
\eqref{eq:initial-action}. By \cite[(2.18)]{grw},
\[
 [\mathsf w_i^+,F_{j,0}]=\delta_{ij}\mathsf v_i
 =[E_{i,0},\mathsf w_j^-].
\]
Substituting $\mathsf w_i^+=-E_{i,1}$ and
$\mathsf w_j^-=-F_{j,1}$ into these identities and using
\eqref{eq:quadratic-normalization}, we obtain \eqref{eq:initial-EF-commutators}.
Finally, substituting $\mathsf w_i^+=-E_{i,1}$ and
$\mathsf w_i^-=-F_{i,1}$ into the two cases of \cite[(2.19)]{grw}
gives \eqref{eq:initial-EE-commutators} and
\eqref{eq:initial-FF-commutators}, respectively.
\end{proof}

\subsection{Images of the Yangian generators}
In $Y(\g)$, the relations in
\cite[(2.2), (2.4), and (2.10)--(2.11)]{gnw} give
\begin{equation}\label{eq:yangian-recursion}
 \begin{gathered}
 [h_{i,r},h_{j,s}]=0,\qquad
 h_{i,r}=[x_{i,r}^{+},x_{i,0}^{-}],\\
 x_{i,r+1}^{+}=\tfrac12[h_{i,1}-\tfrac12h_{i,0}^2,x_{i,r}^{+}],\qquad
 x_{i,r+1}^{-}=-\tfrac12[h_{i,1}-\tfrac12h_{i,0}^2,x_{i,r}^{-}].
 \end{gathered}
\end{equation}

In \eqref{eq:classical-t}, we obtained the quadratic function $t_i$
by reducing $h_i^{(2)}-\tfrac12(h_i^{(1)})^2$ modulo $\hbar Y$
and applying $\psi^*\circ\phi$.
At $\hbar=1$, the same element of $Y$ specializes to
$h_{i,1}-\tfrac12h_{i,0}^2$.

To match the recursions in \eqref{eq:yangian-recursion}
and \eqref{eq:quantum-root-recursion}, we send
$h_{i,1}-\tfrac12h_{i,0}^2$ to $q(T_i)$.
The Chevalley relation gives $K_{i,0}=h_i$, and
\eqref{eq:initial-EF-commutators} with $j=i$ gives
$K_{i,1}=T_i+\tfrac12h_i^2$.

\begin{proposition}\label{prop:yangian-current-identification}
Let $\g$ be of type $E_7$ or $E_8$. There is a unique algebra
homomorphism $\rho_0:Y(\g)\to U/J$ whose values on the generators
with $r=0,1$ are given by
\begin{equation}\label{eq:yangian-generator-assignment}
 \begin{aligned}
 x_{i,0}^{+}&\longmapsto q(E_{i,0}),&
 x_{i,0}^{-}&\longmapsto q(F_{i,0}),&
 h_{i,0}&\longmapsto q(h_i),\\
 x_{i,1}^{+}&\longmapsto q(E_{i,1}),&
 x_{i,1}^{-}&\longmapsto q(F_{i,1}),&
 h_{i,1}&\longmapsto q(T_i+\tfrac12h_i^2).
 \end{aligned}
\end{equation}
The homomorphism $\rho_0$ is surjective and satisfies
\[
 \rho_0(x_{i,r}^+)=q(E_{i,r}),\qquad
 \rho_0(x_{i,r}^-)=q(F_{i,r}),\qquad
 \rho_0(h_{i,r})=q(K_{i,r})
\]
for $1\le i\le\ell$ and $r\ge0$.
\end{proposition}
\begin{proof}
Since $\g$ is simple, the derived algebra $\g'=[\g,\g]$ equals $\g$.
In types $E_7$ and $E_8$, every principal $2\times2$ submatrix of the
Cartan matrix has determinant $3$ or $4$, and $n_{ij}=-1$ for adjacent
nodes. Thus it suffices to verify relations (2.14)--(2.19) of
\cite[Theorem~2.13]{gnw} under the assignment
\eqref{eq:yangian-generator-assignment}.

First consider the representatives in $U$. The weights $\alpha_j$ and
$-\alpha_j$ of $E_{j,s}$ and $F_{j,s}$ give (2.15) for $s=0,1$.
The Chevalley--Serre relations give (2.16) for $r+s=0$ and (2.19).
Since $T_i$ represents the image of $h_{i,1}-\tfrac12h_{i,0}^2$,
the case $r+s=1$ of (2.16) and the relations (2.17)--(2.18)
are exactly the identities of Lemma~\ref{lem:initial-root}.

As $[h_i,h_j]=[h_i,T_j]=0$ in $U$, only the case $r=s=1$ of (2.14)
remains. In $U/J$, \eqref{eq:Tcomm} gives
\[
 [q(T_i+\tfrac12 h_i^2),q(T_j+\tfrac12 h_j^2)]
 =[q(T_i),q(T_j)]=0.
\]

The assignment \eqref{eq:yangian-generator-assignment} therefore
extends uniquely to a homomorphism $\rho_0:Y(\g)\to\A$. Its image
contains $q(\g)$, which generates $\A$, so $\rho_0$ is surjective.

Applying $\rho_0$ to \eqref{eq:yangian-recursion} gives
\[
 \rho_0(x_{i,r+1}^{\pm})=\pm\tfrac12[q(T_i),\rho_0(x_{i,r}^{\pm})].
\]
By \eqref{eq:yangian-generator-assignment},
$\rho_0(x_{i,0}^+)=q(E_{i,0})$ and $\rho_0(x_{i,0}^-)=q(F_{i,0})$.
Using \eqref{eq:quantum-root-recursion}, we obtain by induction on $r$
that $\rho_0(x_{i,r}^+)=q(E_{i,r})$ and
$\rho_0(x_{i,r}^-)=q(F_{i,r})$.
Finally,
\[
 \rho_0(h_{i,r})=[\rho_0(x_{i,r}^+),\rho_0(x_{i,0}^-)]
 =[q(E_{i,r}),q(F_{i,0})]=q(K_{i,r}).\qedhere
\]
\end{proof}

\begin{proof}[Proof of Theorem~\ref{thm:K-commutativity}]
Applying the homomorphism $\rho_0$ of
Proposition~\ref{prop:yangian-current-identification}
to $[h_{i,r},h_{j,s}]=0$ in \eqref{eq:yangian-recursion}, we obtain
\[
 [q(K_{i,r}),q(K_{j,s})]=\rho_0([h_{i,r},h_{j,s}])=0.\qedhere
\]
\end{proof}
This completes the proof of Theorem~\ref{thm:quantum-integrable-systems}
in types $E_7$ and $E_8$.

\paragraph{Use of generative AI}
ChatGPT (GPT-6.2 Astra) was used to prepare and revise this manuscript
and to help reorganize and check the mathematical arguments and examples.

\end{document}